\documentclass[12pt, a4paper, reqno]{amsart}

\usepackage{amsmath, amssymb, amsthm, kotex}
\usepackage[T1]{fontenc}
\usepackage[utf8]{inputenc}
\usepackage[all]{xy}
\usepackage[
  margin=1.5cm,
  includefoot,
  footskip=30pt,
  ]{geometry}
\usepackage{xcolor}
\usepackage[colorlinks=true,citecolor=cyan,linkcolor=magenta, urlcolor=blue, filecolor=green, backref=page]{hyperref}
\usepackage{indentfirst}

\usepackage{graphicx}
\usepackage{subcaption}

\newcommand{\cA}{\mathcal{A}}

\newcommand{\cE}{\mathcal{E}}
\newcommand{\cF}{\mathcal{F}}
\newcommand{\cG}{\mathcal{G}}

\newcommand{\bF}{\mathbb{F}}

\newcommand{\bQ}{\mathbb{Q}}

\newcommand{\bZ}{\mathbb{Z}}

\DeclareMathOperator{\Aut}{Aut}

\DeclareMathOperator{\ST}{ST}

\DeclareMathOperator{\WVST}{WVST}
\DeclareMathOperator{\VST}{VST}

\DeclareMathOperator{\even}{even}

\DeclareMathOperator{\odd}{odd}
\DeclareMathOperator{\ord}{ord}

\theoremstyle{plain}
\newtheorem{theorem}{Theorem}[section]
\newtheorem{lemma}[theorem]{Lemma}
\newtheorem{proposition}[theorem]{Proposition}

\newtheorem{definition}[theorem]{Definition}

\theoremstyle{definition} 

\newtheorem{conjecture}{Conjecture}

\theoremstyle{remark} 

\DeclareFontFamily{U}{wncy}{}
\DeclareFontShape{U}{wncy}{m}{n}{<->wncyr10}{}
\DeclareSymbolFont{mcy}{U}{wncy}{m}{n}
\DeclareMathSymbol{\Sha}{\mathord}{mcy}{"58}

\newcommand{\lp}{\left(}
\newcommand{\rp}{\right)}
\newcommand{\lara}[1]{\left\langle #1 \right\rangle}
\newcommand{\lbrb}[1]{\lp #1 \rp}
\newcommand{\lcrc}[1]{\left\{ #1 \right\}}

\title{Lower-order Bias in the Vertical Sato--Tate distribution and murmurations}
\author{Keunyoung Jeong}
\address{Department of Mathematics Education, Chonnam National University, 77, Yongbong-ro, Buk-gu, Gwangju 61186, Korea}
\email{keunyoung@jnu.ac.kr}

\author{Gyeongwon Oh}
\address{Department of Mathematics Education, Chonnam National University, 77, Yongbong-ro, Buk-gu, Gwangju 61186, Korea}
\email{wongyeong90@jnu.ac.kr}

\author{Minseog Yang}
\address{Department of Mathematics Education, Chonnam National University, 77, Yongbong-ro, Buk-gu, Gwangju 61186, Korea}
\email{zsefv7065@gmail.com}

\begin{document}

\begin{abstract}
We study the vertical Sato--Tate distribution of elliptic curves, with particular emphasis on the distribution weighted by the root number. 
We first conjecture that the weighted vertical Sato--Tate distribution converges to the classical Sato--Tate distribution when the prime grows sufficiently slowly relative to the size of the family.
We define the asymmetry function as the signed difference between the two tails of the distribution.
Our main conjecture is that the asymmetry function of the weighted vertical Sato--Tate distribution, divided by the corresponding murmuration function, converges to the universal shape
\begin{align*}
\Psi(t)=-\frac{8}{3\pi}(1-t^2)^{\frac{3}{2}}.
\end{align*}
This conjecture describes the asymmetric component of the lower-order bias and separates its arithmetic amplitude from its universal shape.
We further conjecture that the same universal shape appears in the unweighted distribution.
We provide a heuristic and numerical evidence for the universal shape conjecture in both conductor and naive-height orderings. 
We also establish a vertical Sato--Tate theorem in the height aspect and obtain partial results toward its weighted analogue.
\end{abstract}

\maketitle

\section{Introduction}

Let $E$ be an elliptic curve over $\bQ$ and let $a_p(E)$ denote the trace of Frobenius at $p$.
By the Hasse--Weil bound, $|a_p(E)| \leq 2\sqrt{p}.$
The celebrated Sato--Tate conjecture, proved in \cite{BGHT}, describes the distribution of $a_p(E)$ as $p$ varies for a fixed elliptic curve $E$.
More precisely, for an elliptic curve $E$ without complex multiplication whose conductor is $N(E)$ and any interval $I  \subset [-1, 1]$, we have
\begin{align*}
    \lim_{X \to \infty} \frac{\# \lcrc{p \leq X : \frac{a_p(E)}{2\sqrt{p} } \in I, p \nmid N(E) } }{\# \lcrc{p \leq X} }
    = \frac{2}{\pi}\int_I \sqrt{1-t^2} dt.
\end{align*}
In other words, the normalized Frobenius traces are equidistributed with respect to the Sato--Tate measure $\mu_{\ST}$ on $[-1,1]$, defined by $d\mu_{\ST}(t) := \frac{2}{\pi}\sqrt{1-t^2}\,dt.$

One may also consider a vertical analogue of the Sato--Tate conjecture.
In the vertical setting, we fix a prime $p$ and vary the elliptic curves in a family.
Birch \cite{Bir} established a vertical Sato--Tate law for the elliptic curve family
\begin{align*}
    E : y^2 = x^3 + ax + b, \qquad a, b \in \bF_p
\end{align*}
with non-zero discriminant.
Let $\cE_p$ be the set of such elliptic curves.
Then, \cite[Theorem 1]{Bir} shows that
\begin{align*}
    \lim_{p \to \infty} \frac{\# \lcrc{E \in \cE_p : \frac{a_p(E)}{2\sqrt{p}} \in I }  }{ \# \cE_p }
    = \frac{2}{\pi}  \int_I \sqrt{1-t^2} dt
    = \mu_{\ST}(I)
\end{align*}
for any interval $I \subset [-1, 1]$.

If one knows the distribution of reductions modulo $p$ of a family of elliptic curves over $\bQ$, then one can extend the vertical Sato--Tate theorem for that family.
Since there are infinitely many elliptic curves, it is important to choose an ordering of elliptic curves.
One usual choice is the naive height.
For an elliptic curve $E$ over $\bQ$, there are unique integers $A, B$ such that there is no prime $p$ satisfying $p^4 \mid A$ and $p^6 \mid B$, and $E$ is written by the equation $y^2 = x^3 + Ax + B$.
We define the naive height by
\begin{align*}
    H(E) := \max \lcrc{4|A^3|, 27|B|^2},
\end{align*}
and 
\begin{align*}
    \cE_h(X, Y) := \lcrc{E/\bQ : X \leq H(E) < Y}, \qquad \cE_h(X) := \cE_h(0, X).
\end{align*}
Here, both denote sets of isomorphism classes of elliptic curves.
Since Cho--Jeong \cite{CJ} studied the distribution of the reductions modulo $p$ of the elements in $\cE_h(X)$ for prime $p \geq 5$, we can obtain the vertical Sato--Tate theorem for $\cE_h(X)$.
More precisely, for $p = p(X) \geq 5$ a prime satisfying $p \to \infty$ and $p = o(X^{\frac{1}{3}})$ as $X \to \infty$,
\begin{align} \label{eqn: nonwt main}
   \lim_{X \to \infty} \frac{\# \lcrc{E \in \cE_{h}(X) : \frac{a_p(E)}{2\sqrt{p}} \in I, p \nmid N(E)  }  }{\# \cE_h(X)}
    = \frac{2}{\pi} \int_I \sqrt{1-t^2}dt. 
\end{align}
We emphasize that the prime $p$ should be sufficiently small compared to $X$ (cf. Proposition \ref{prop: vst nonwt}).

Another notable choice of the ordering parameter is the conductor. 
Recall that $N(E)$ is the conductor of the elliptic curve $E$.
Let 
\begin{align*}
    \cE(X, Y) := \lcrc{E/\bQ : X \leq N(E) < Y}, \qquad 
    \cE(X) := \cE(0, X).
\end{align*}
It is reasonable to expect the conductor analogue of \eqref{eqn: nonwt main}, which is
\begin{align*}
    \lim_{X \to \infty} \frac{\# \lcrc{E \in \cE(X) : \frac{a_p(E)}{2\sqrt{p}} \in I, p\nmid N(E) }  }{\# \cE(X)}
    = \frac{2}{\pi} \int_I \sqrt{1-t^2}dt.
\end{align*}
However, even the asymptotic behavior of $\#\cE(X)$ is not known yet.
Due to Duke--Kowalski \cite{DK}, we have $X^{\frac{5}{6}} \ll \# \cE(X) \ll X ^{1 + \epsilon}$.
For this topic, see Watkins \cite[\S 4.1, 4.2]{Wat} and Shankar--Shankar--Wang \cite{SSW}.

\smallskip 
Recently, the phenomenon called murmuration was observed and attracted many mathematicians. 
Let $r(E)$ be the algebraic rank of the elliptic curve, and let
\begin{align*}
    \cE_r(X, Y) := \lcrc{E/\bQ : X \leq N(E) < Y, r(E) = r }.
\end{align*}
He--Lee--Oliver--Pozdnyakov \cite{HLOP} observed that the function
\begin{align*}
    \frac{1}{\# \cE_r(X, Y) } \sum_{E \in \cE_r(X, Y)} a_p(E)
\end{align*}
has an unexpected oscillation, which is now called murmuration. 
Some important observations immediately follow.
First, it may be natural to study
\begin{align*}
    M(p;X, Y) :=  
    \frac{1}{\#\cE(X, Y)} \sum_{E \in \cE(X, Y)}a_p(E)w(E),
\end{align*}
where $w(E)$ is the root number of $E$, rather than a given rank subfamily. 
Second, the graphs of $M(p;X, cX)$ in $p \in [X, cX]$ for different $X$ look similar (cf. \cite{Sut22}).
This is sometimes called the scaling invariance. 
Third, murmurations are not confined to elliptic curves; they have been established, conditionally in some cases, for several other families of $L$-functions.
These include Dirichlet characters \cite{LOP}, newforms of fixed even weight in the squarefree level aspect \cite{Zub} (see also \cite{NRWX}), level-one modular forms in the weight aspect \cite{BBLL}, level-one weight-zero Maass cusp forms in the Laplace-eigenvalue aspect \cite{BLL+}, and Hecke $L$-functions attached to nontrivial class-group characters of imaginary quadratic fields \cite{Wan}.
For elliptic curves, Sawin--Sutherland \cite{SS} studied murmurations in the height aspect and proposed an explicit formula for the corresponding murmuration density.
They proved a smoothed analogue of this conjecture and verified the conjectural formula numerically.

Finally, prime averaging is needed to detect the murmuration in some cases.
Let $\cF$ be a family of self-dual automorphic objects with a suitable height function. 
Following Sarnak \cite{Sar}, we call $M_c$ a murmuration function associated with the conductor interval $[X, cX)$, if there exists $0 \leq \gamma  < 1$ such that for $P \asymp X$,
\begin{align*}
    \frac{1}{\# \cF(X, cX)} \sum_{f \in \cF(X, cX)} a_p(f)w(f) = M_c \lbrb{\frac{p}{X}} + R(p, X)
\end{align*}
where the local oscillatory term $R(p, X)$ satisfies 
\begin{align*}
    \frac{1}{\# \lcrc{p : |p-P| \leq H} }\sum_{P-H \leq p \leq P+H}R(p, X) = o(1)
\end{align*}
for $X^{\gamma}\leq H=o(X)$.
The murmuration emerges in the transition range $P\asymp X$ after local averaging over primes $p$ near $P$.

\smallskip

Motivated by the murmurations, we study the vertical Sato--Tate weighted by the root number.
We consider the limit 
\begin{align*}
\lim_{X\to \infty}\frac{\# \lcrc{E \in \cE(X) : \frac{a_p(E)w(E)}{2\sqrt{p}} \in I, p\nmid N(E) }  }{\# \cE(X)},
\end{align*}
and its height ordering analogue.
We expect that the distribution goes to the Sato--Tate distribution if $p$ is sufficiently small compare to $X$.

\begin{conjecture} \label{conj: VSTW}
Let $p = p(X) \geq 5$ be a prime such that $p \to \infty$ and $p = o(X^{\frac{1}{3}})$ as $X \to \infty$.
Then, 
\begin{align*}
\lim_{X\to \infty}\frac{\# \lcrc{E \in \cE(X ) : \frac{a_p(E)w(E)}{2\sqrt{p}} \in I, p\nmid N(E) }  }{\# \cE(X )}= \frac{2}{ \pi} \int_I \sqrt{1 - t^2} dt
\end{align*}
and the same result holds for $\cE_h(X)$.
\end{conjecture}

In this paper, we provide the partial results for Conjecture \ref{conj: VSTW}.
We show that an equidistribution statement for the root numbers implies Conjecture \ref{conj: VSTW} (cf. Theorem \ref{thm: wt dist conj1}).
On the other hand, we prove Conjecture \ref{conj: VSTW} for a family of elliptic curves constructed by Bhargava--Shankar \cite{BS} under the additional assumption $p \equiv 1 \pmod{4}$ and $p \leq X^{\frac{1}{3} - \delta}$ for some $0 < \delta < \frac{1}{3}$ (cf. Theorem \ref{thm: cF conj1}).

We recall that a probability density function $\rho$ of a random variable $Y$ on $[-1, 1]$ is symmetric if $\rho(t) = \rho(-t)$ for any $t \in [-1, 1]$.
Hence, for $\rho$ on $[-1, 1]$, we define the following asymmetry function for $\rho$, which measures the difference between the two tails of the distribution:
\begin{align} \label{eqn: asy basic form}
    A_{\rho}(t) := \int_{-1}^t \rho(x) dx + \int_{-1}^{-t} \rho(x) dx - 1
    = \int_{-1}^{-t} \rho(x) dx - \int_{t}^1 \rho(x) dx.
\end{align}
We note that if $A_{\rho}(t) > 0$ for $t > 0$, then
the negative tail is thicker than the positive tail.

We will introduce the asymmetry function for the Sato--Tate distribution weighted by the root number. 
For a fixed $c>1$, $X>0$ and a prime $p \geq 5$, we consider the measure on $[-1, 1]$ defined by
\begin{align*}
    \mu_{\mathrm{WVST}}\lbrb{\lcrc{t} } := \frac{\# \lcrc{E \in \cE(X, cX) : \frac{a_p(E)w(E)}{2\sqrt{p}} = t, p \nmid N(E)}}{ \# \cE(X, cX)}, \qquad 
    \mu_{\mathrm{WVST}}(I) := \sum_{\substack{t \in I \\ 2t\sqrt{p} \in \bZ }} \mu_{\mathrm{WVST}}(\lcrc{t}).
\end{align*}
We also define the mass by
\begin{align*}
    m_{c, X ,p} := \mu_{\mathrm{WVST}}([-1, 1]) = \frac{\# \lcrc{E \in \cE(X, cX) : p \nmid N(E)}}{\# \cE(X, cX)}.
\end{align*}
For a fixed prime $p$, this is a discrete distribution.
By assigning half weight at the boundary point, we define the distribution function for $\mu_{\mathrm{WVST}}$ by
\begin{align*}
    F_{c, X, p}(t)&:=
    \frac{1}{\# \cE(X, cX)}
    \# \lcrc{E \in \cE(X, cX) : \frac{a_p(E)w(E)}{2\sqrt{p}} < t, p \nmid N(E) }  \\
    &+ \frac{1}{\# \cE(X, cX)}\frac{1}{2}\# \lcrc{E \in \cE(X, cX) : \frac{a_p(E)w(E)}{2\sqrt{p}} = t,  p \nmid N(E) }
    .
\end{align*}
We note that for $\rho_{c, X, p}(t) := \mu_{\mathrm{WVST}}(\lcrc{t} )$, 
\begin{align*}
    F_{c, X, p}(t) = \sum_{s < t} \rho_{c, X, p}(s) + \frac{1}{2}\rho_{c, X, p}(t).
\end{align*}
Hence, $\rho_{c, X, p}(t)$ is symmetric if and only if $F_{c, X,p}(t) + F_{c, X, p}(-t) = m_{c, X, p}$ for each $t$ by \eqref{eqn: asy basic form}.
Therefore, it is natural to define the asymmetry function by
\begin{align} \label{eqn: def A c X p t}
    A_{c, X, p}(t) := F_{c, X, p}(t) + F_{c, X, p}(-t) - m_{c, X, p}. 
\end{align}
Let us introduce 
\begin{align*}
    g_t(z) := \textbf{1}_{z < -t} + \frac{1}{2} \textbf{1}_{z = -t} - \textbf{1}_{z>t} - \frac{1}{2} \textbf{1}_{z=t}, \qquad t \in [-1, 1].
\end{align*}
Then, we have
\begin{align*}
    A_{c, X, p}(t) =  \frac{1}{\# \cE(X, cX)} \sum_{\substack{E \in \cE(X, cX) \\ p \nmid N(E) }} g_t \lbrb{\frac{a_p(E)w(E)}{2\sqrt{p}}}.
\end{align*}

However, it is difficult to detect $A_{c, X, p}(t)$ numerically for two reasons. 
First, it is of size roughly $\sqrt{p}^{-1}$.
Second, averaging over primes may be necessary to suppress the local oscillatory term.
The first issue can be easily handled by multiplying by $\sqrt{p}$.
Following \cite{Sar}, it may suffice to average over primes in a short interval of $X^{\frac{1}{6}+\epsilon}$ for $\epsilon > 0$.
In this paper, however, we take a long interval of size $X$.
Another important feature is that we use the conductor $N(E)$ rather than $H(E)$, following a suggestion of Jonathan Bober recorded in \cite[p. 6]{SS}.

\begin{definition} \label{def: cA}
Fix $c>1$, $X>0$, and an interval $J\subset(0,\infty)$ with midpoint $v_J$.
For $t\in[-1,1]$, we define
\begin{align*}
\cA_{c,X,J}(t)
:= \frac{1}{\#\cE(X,cX)}
\sum_{E\in\cE(X,cX)}
\frac{\log(N(E)v_J)}{N(E)|J|}
\sum_{\substack{p/N(E)\in J\\p\nmid N(E)}}
\sqrt p\,
g_t\left(\frac{a_p(E)w(E)}{2\sqrt p}\right).
\end{align*}
The height-ordering analogue is defined similarly.
\end{definition}

Let 
\begin{align*}
    B_{c, X}(J) &:=
    \frac1{\#\cE(X, cX)}
    \sum_{E\in\cE(X, cX)}
    \frac{\log ( N(E)v_J)}{N(E)|J|} 
    \sum_{\substack{\frac{p}{N(E)}\in J \\p\nmid N(E)}} a_p(E)w(E),
\end{align*}
We note that $B_{c, X}(J)$ is a conductor shell analogue of the murmuration statistic studied by Sawin--Sutherland \cite[(1)]{SS}, with an additional normalization by $|J|$ and the exclusion of primes of bad reduction.
Let $B_{h, X}(J)$ be the corresponding statistic with cumulative height ordering.
Since the contribution from primes of bad reduction is $o(1)$ as $X\to\infty$ for each fixed $J$, \cite[Conjecture 1]{SS} is equivalent to
\begin{align*}
    \lim_{X \to \infty} B_{h, X}(J) = \frac{1}{|J|} \int_J M_h(u) du
\end{align*}
where $M_h$ is the murmuration density function of elliptic curves with height order.
We define the unweighted version,
\begin{align*}
    \cA_{c, X, J}^0(t) &:= \frac{1}{\# \cE(X, cX)}
    \sum_{E \in \cE(X, cX)} \frac{\log (N(E)v_J)}{N(E)|J|} \sum_{\substack{\frac{p}{N(E)} \in J \\ p \nmid N(E)}} \sqrt{p} \, g_t\lbrb{\frac{a_p(E)}{2 \sqrt{p}}}, \\
    B_{c, X}^0(J) &:=
    \frac1{\# \cE(X, cX)}
    \sum_{E\in \cE(X, cX)}
    \frac{\log (N(E)v_J)}{N(E)|J|} 
    \sum_{\substack{\frac{p}{N(E)}\in J \\p\nmid N(E)}} a_p(E).
\end{align*}
Also, let 
\begin{align*}
\Psi_{\mathrm{tilt}}(t) := 
    -\frac{8}{3 \pi} (1-t^2)^{\frac{3}{2}}, \qquad t \in [-1, 1].
\end{align*}

Our main conjecture is that the first moment $B$ determines the amplitude of the asymmetry function $\cA$, while its normalized shape $\Psi$ is universal.

\begin{conjecture} \label{conj: asymmetry}
Fix $c> 1$ and an interval $J \subset (0,\infty)$.
For both the conductor order and the height order, we have
\begin{align*}
    \lim_{\substack{X \to \infty \\ B_{c, X}(J) \neq 0}}
    \left\|
        \frac{\cA_{c, X,J}}{B_{c, X}(J)}
        - \Psi_{\mathrm{tilt}}
    \right\|_{L^2(0,1)} = 0, \qquad 
    \lim_{\substack{X \to \infty \\ B_{c, X}^0(J) \neq 0}}
    \left\|
        \frac{\cA_{c, X,J}^0}{B_{c, X}^0(J)}
        - \Psi_{\mathrm{tilt}}
    \right\|_{L^2(0,1)} &= 0.
\end{align*}
\end{conjecture}

The current form of Conjecture \ref{conj: asymmetry} arose from two refinements. 
Our first candidate for the universal shape $\Psi(t)$ was
\begin{align*}
    \Psi_{\mathrm{tr}}(t) := -\frac{2}{\pi} \sqrt{1 - t^2}
\end{align*}
which arises as the first variation of the Sato--Tate density under a naive translation.
However, subsequent numerical experiments suggest that $\Psi_{\mathrm{tilt}}$ provides a better model.
Second, we initially focused on the vertical Sato--Tate distribution weighted by the root number, but later realized that the same heuristic also applies to the unweighted distribution. 

\begin{figure}[htbp]
    \centering

    \begin{subfigure}[t]{0.48\textwidth}
        \centering
        \includegraphics[width=\textwidth]
        {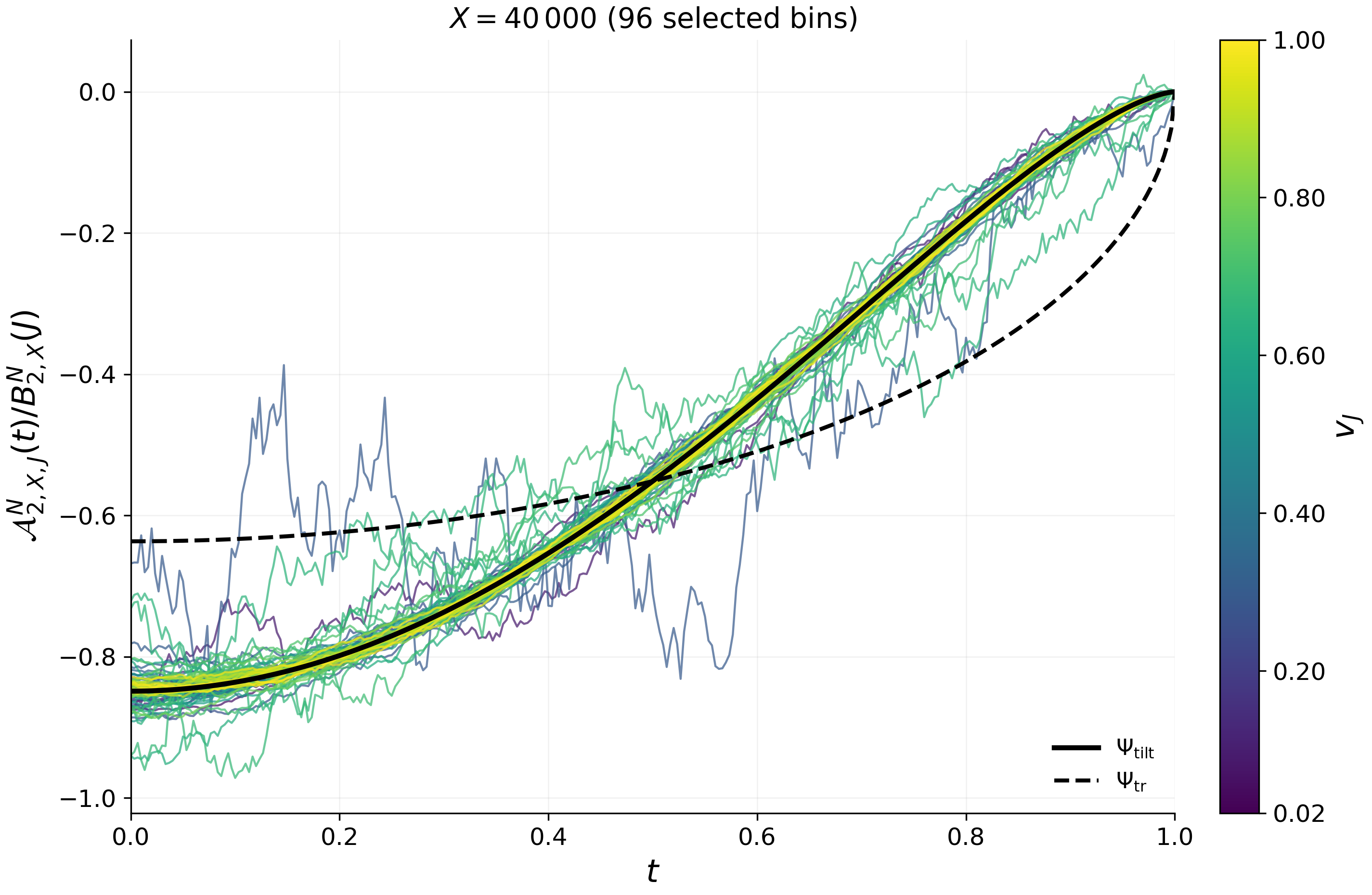}
        \caption{Weighted, conductor order.}
        \label{fig:intro cond}
    \end{subfigure}
    \hfill
    \begin{subfigure}[t]{0.48\textwidth}
        \centering
        \includegraphics[width=\textwidth]
        {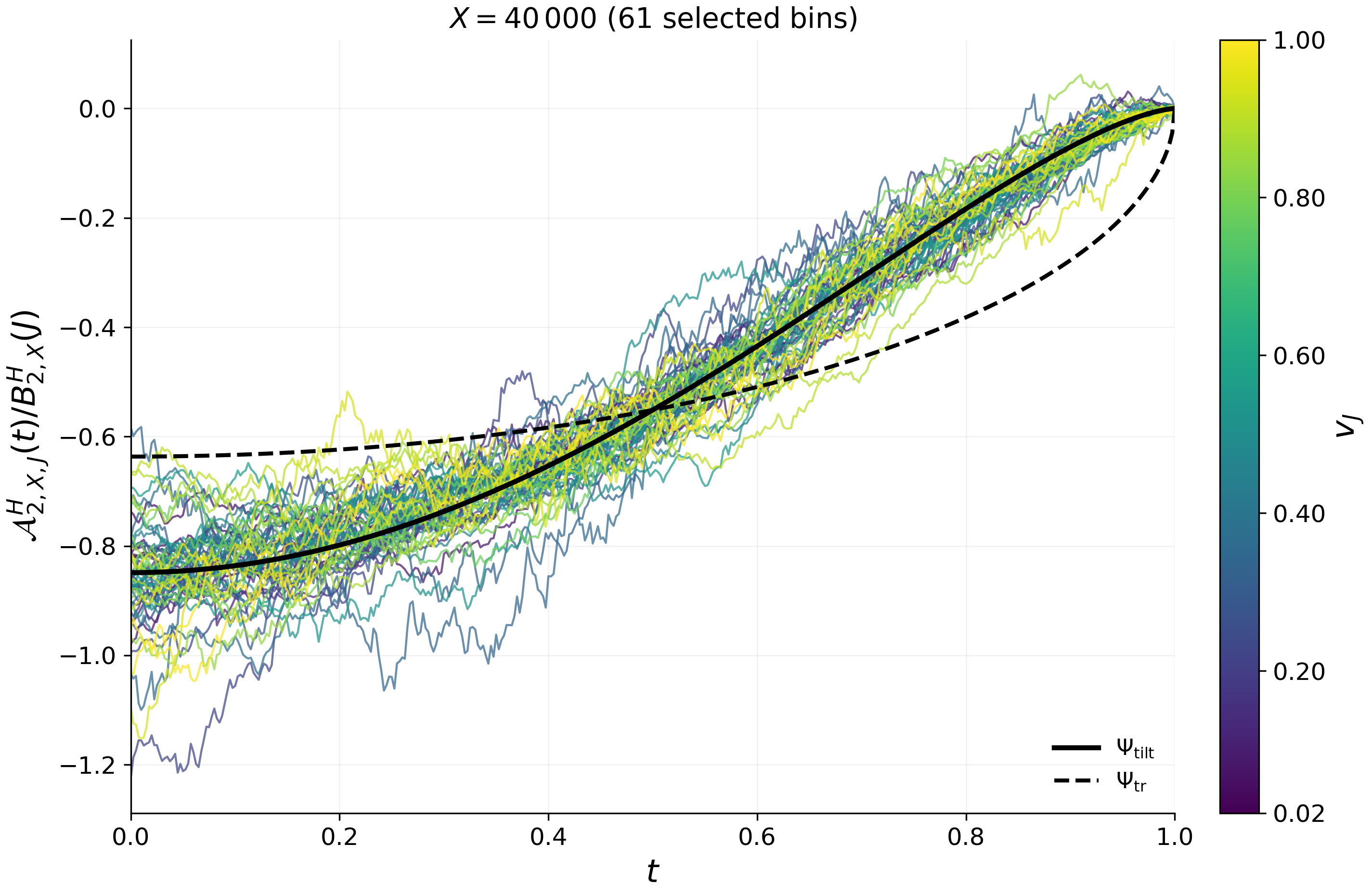}
        \caption{Weighted, height order.}
        \label{fig:intro height}
    \end{subfigure}

    \par\medskip

    \begin{subfigure}[t]{0.48\textwidth}
        \centering
        \includegraphics[width=\textwidth]
        {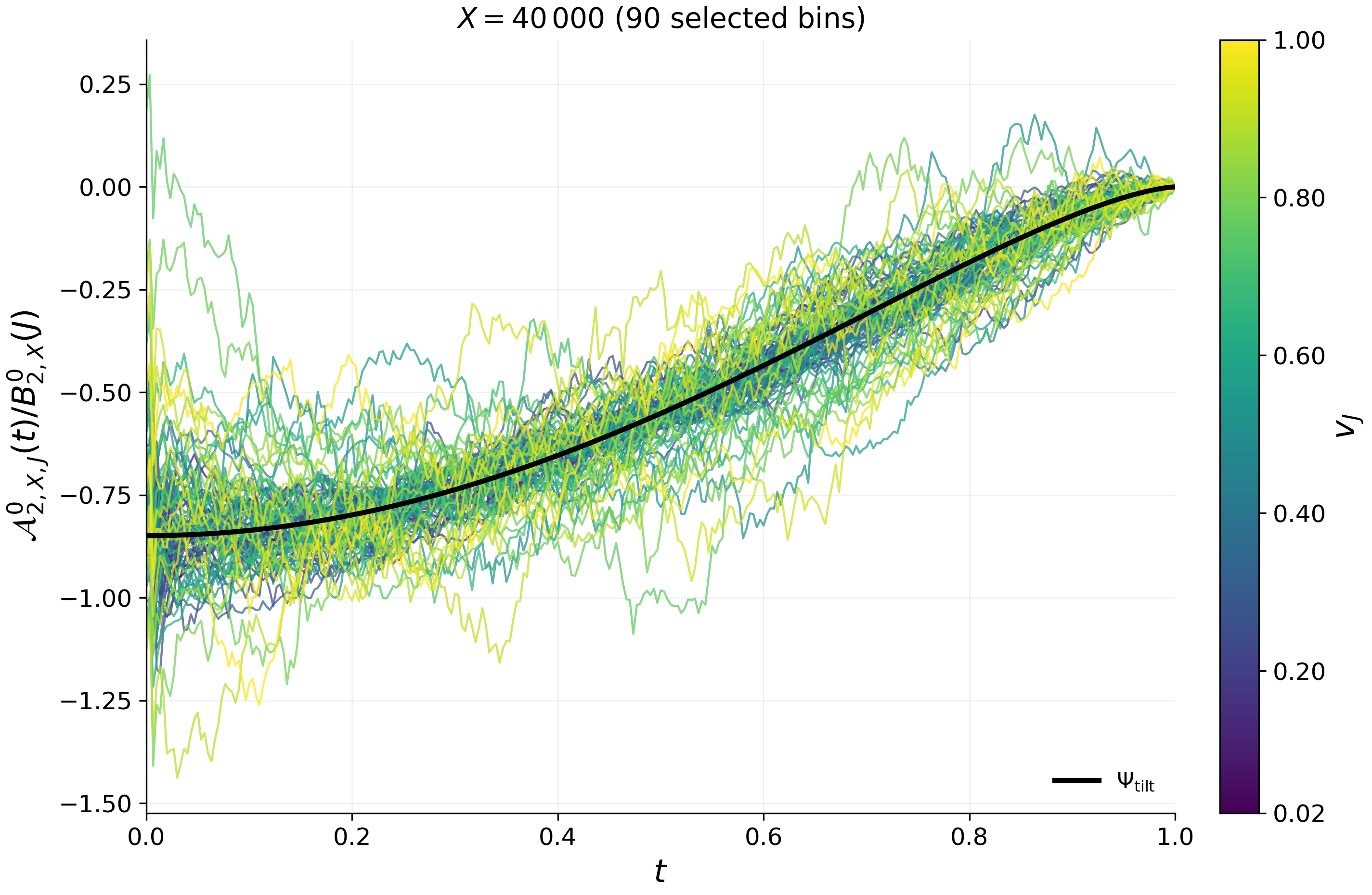}
        \caption{Unweighted, conductor order.}
        \label{fig:intro unwt}
    \end{subfigure}
    \begin{subfigure}[t]{0.48\textwidth}
        \centering
        \includegraphics[width=\textwidth]
        {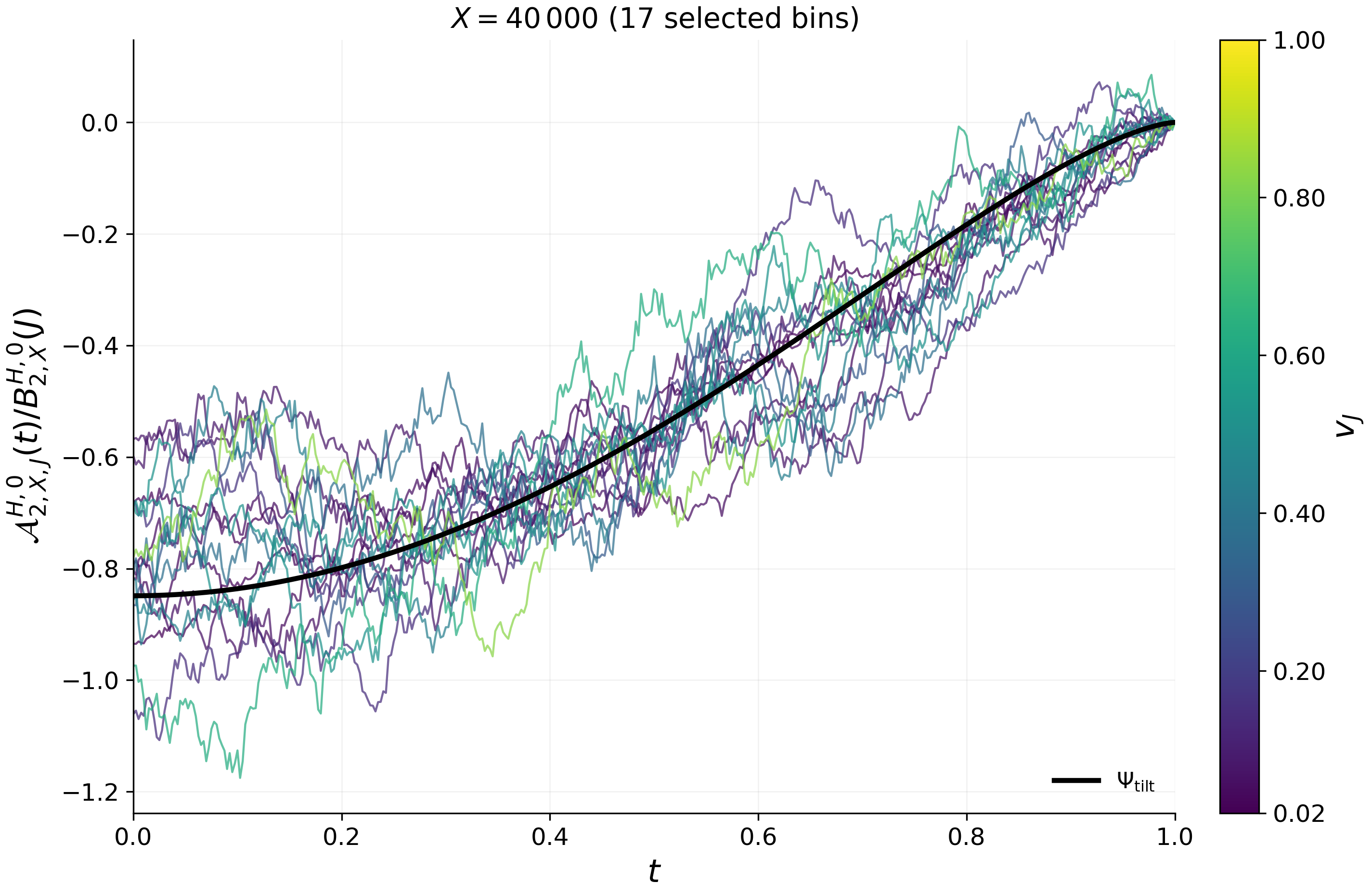}
        \caption{Unweighted, height order.}
        \label{fig:intro unwt ht}
    \end{subfigure}

    \caption{Numerical evidence for Conjecture \ref{conj: asymmetry}. Normalized asymmetry profiles for $c=2$ and $X=40000$: (a) weighted conductor ordering (96 bins), (b) weighted height ordering (61 bins), (c) unweighted conductor ordering (90 bins), and (d) unweighted height ordering (17 bins). Colors indicate $v_J$. Solid black curves show $\Psi_{\mathrm{tilt}}$; dashed black curves in (a) and (b) show $\Psi_{\mathrm{tr}}$.}
    \label{fig:Intro}
\end{figure}

Figure \ref{fig:Intro} provides numerical evidence for Conjecture \ref{conj: asymmetry}, with $c = 2$ and $X = 40 \, 000$.
In each case, we exclude the intervals $J$ for which $B_{c, X}(J)$ or $B_{c, X}^0(J)$ is too close to $0$.
In Figure \ref{fig:intro cond} and Figure \ref{fig:intro height}, 
we plot the normalized asymmetry function 
\begin{align*}
\frac{\cA_{c, X, J}(t)}{B_{c, X}(J)}
\end{align*}
as a colored curve, with the color indicating the midpoint $v_J$ of $J$ for each selected interval $J$. 
We also plot $\Psi_{\mathrm{tilt}}$ and $\Psi_{\mathrm{tr}}$ on the same axes for comparison. 
Figure \ref{fig:intro cond} presents conductor-order data, whereas Figure \ref{fig:intro height} presents height-order data. 
In both cases, $\Psi_{\mathrm{tilt}}$ provides a better fit to the normalized asymmetry function. 
Figure \ref{fig:intro unwt} and Figure \ref{fig:intro unwt ht} show the corresponding unweighted data.
Comparing Figure \ref{fig:intro cond} and Figure \ref{fig:intro unwt}, the weighted one is visibly less noisy.
This is consistent with the larger magnitude of $B_{c,X}(J)$, which reflects the murmuration contribution in the weighted case.
In Figure \ref{fig:intro unwt ht}, only $17$ bins remain because the unweighted amplitudes are small relative to their standard errors.
We provide the corresponding numerical computation later (cf. \eqref{eqn: R R0} and Table \ref{tbl}).

In the case of primitive Dirichlet characters, one can consider the analogue conjectures on the conductor order.  
In this case, Conjecture \ref{conj: VSTW} and Conjecture \ref{conj: asymmetry} for the weighted version by the root number are both true. 
We will give the proof in the upcoming paper \cite{JO}.

\smallskip 

The remainder of the paper is organized as follows.
In Section \ref{sec: heu}, we explain the heuristic underlying Conjecture \ref{conj: asymmetry}.
In Section \ref{sec: WVST}, we study Conjecture \ref{conj: VSTW} in the height aspect.
We prove the unweighted vertical Sato--Tate statement \eqref{eqn: nonwt main} and give some partial results.
Finally, in Section \ref{sec: data}, we present numerical evidence for Conjecture \ref{conj: asymmetry}.
The code used for the numerical experiments in this paper is publicly available at \url{https://github.com/KeunyoungJ/Bias_vST_public}.

\smallskip 

\textbf{Acknowledgement.} 
The idea for this paper grew out of a graduate course in the Department of Mathematics Education at Chonnam National University during the summer of 2026.
The authors thank all participants for their active participation and helpful discussions.
K. Jeong and G. Oh were supported by the National Research Foundation of Korea(NRF) grant funded by the Korean government(MIST) (RS-2024-00341372 and RS-2024-00415601). 

\smallskip 

\textbf{AI disclosure.}
The authors used ChatGPT (GPT-5.6 through GPT-6.2) during the research and preparation of this paper.
The initial idea of this paper came from the authors' expectation that the murmuration phenomenon suggests a lower-order bias in the vertical Sato--Tate distribution.
ChatGPT was used to explore this idea and contributed to the development of mathematical formulations, heuristics, and arguments.
In particular, it suggested the shape function $\Psi_{\mathrm{tilt}}$ appearing in our main conjecture, and played a substantial role in developing the mathematical arguments used in the proofs of Theorems \ref{thm: wt dist conj1} and \ref{thm: cF conj1}.
The resulting arguments were subsequently revised by the authors.
All code used for the numerical experiments was generated using ChatGPT.
The authors take full responsibility for the accuracy of the entire paper, including its mathematical arguments and numerical results.

\section{Heuristic} \label{sec: heu}

Suppose that a measure $\mu$ on $[-1, 1]$ satisfies
\begin{align*}
    d\mu(z) = (1 + h(z)) d\mu_{\ST}(z).
\end{align*}
for $h \in L^2([-1, 1], \mu_{\ST})$ and let $h = h_{\mathrm{odd}} + h_{\mathrm{even}}$ where
\begin{align*}
    h_{\odd}(t) := \frac{h(t) - h(-t)}{2}, \qquad 
    h_{\even}(t) := \frac{h(t) + h(-t)}{2}.
\end{align*}
Since the Sato--Tate distribution is symmetric, $h_{\even}$ is even, and $g_t$ and $h_{\mathrm{odd}}$ are odd functions, we have
\begin{align*}
    \int g_t(z) d\mu(z) 
    &= \int g_t(z) d\mu_{\ST}(z)+ \int g_t(z) h_{\mathrm{odd}}(z) d\mu_{\ST}(z)
    +\int g_t(z) h_{\mathrm{even}}(z) d\mu_{\ST}(z) \\
    &= \int g_t(z) h_{\mathrm{odd}}(z) d\mu_{\ST}(z).
\end{align*}
Let $U_n$ be the Chebyshev polynomials of the second kind so that 
\begin{align*}
    U_n(\cos \theta) = \frac{\sin \lbrb{(n+1)\theta} }{\sin \theta}.
\end{align*}
Since $\lcrc{U_n}$ form an orthonormal basis of $L^2([-1, 1], \mu_{\ST})$, we have
\begin{align*}
    h_{\mathrm{odd}}(z) = \sum_{j\geq 0} c_{2j+1} U_{2j+1}(z).
\end{align*}
Also, we have
\begin{align*}
    c_1 = \lara{h_{\odd}, U_1 }_{\ST} 
    =  \int U_1 h_{\odd}(z) d \mu_{\ST}(z) 
    =  \int U_1 (1+h(z)) d \mu_{\ST}(z) 
    = \int U_1(z) \, d\mu(z).
\end{align*}

The main heuristic is that a nice family of $\mu_X$ on $[-1, 1]$ that satisfies $d\mu_X(z) = (1 + h_X(z)) d\mu_{\ST}(z)$ has a linear approximation for the odd part $h_{X, \odd}$.
More precisely, 
\begin{align} \label{eqn: linear approx heuristic}
\|h_{X, \odd} - c_{1, X}U_1 \|_{L^2(\mu_{\ST})}
     = o(|c_{1, X}|).
\end{align}
Let 
\begin{align*}
    \cA_{\mu}(t) := \int g_t(z) d\mu(z), \qquad B_{\mu} := \int U_1(z) d\mu(z), \qquad \Psi_{\mathrm{tilt}}(t) := \int g_t(z) U_1(z) d \mu_{\mathrm{ST}}(z).
\end{align*}
We note that $B_{\mu} = c_1$ and
\begin{align*}
    \Psi_{\mathrm{tilt}}(t)
    = -4 \int_t^1 z d \mu_{\ST}(z) = -\frac{8}{3\pi}(1-t^2)^{\frac{3}{2}}.
\end{align*}

\begin{lemma} \label{lem: heu to conj}
Suppose that $\mu_X$ satisfies \eqref{eqn: linear approx heuristic} as $X\to\infty$ along the values for which $B_{\mu_X}\neq 0$.
Then,
\begin{align*}
    \lim_{\substack{X\to\infty \\ B_{\mu_X}\neq 0}} \left\| \frac{\cA_{\mu_X}}{B_{\mu_X}} - \Psi_{\mathrm{tilt}} \right\|_{L^2(0,1)} = 0.
\end{align*}
\end{lemma}
\begin{proof}
Let $r_X := h_{X,\mathrm{odd}} - c_{1,X}U_1$.
Since $B_{\mu_X}=c_{1,X}$, we have
\begin{align*}
    \left| \frac{\cA_{\mu_X}(t)}{B_{\mu_X}} - \Psi_{\mathrm{tilt}}(t) \right|
    &= \frac{1}{|B_{\mu_X}|}\left|\int g_t(z)r_X(z)d\mu_{\ST}(z)\right| 
    \leq \frac{\|r_X\|_{L^2(\mu_{\ST})}}{|B_{\mu_X}|} = o(1),
\end{align*}
where we used $\|g_t\|_{L^2(\mu_{\ST})}\leq 1$.
Taking the $L^2(0,1)$ norm completes the proof.
\end{proof}

For a fixed $X>0, c>1$ and a prime $p \geq 5$, let
\begin{align*}
    \mu_{\mathrm{WVST}}\lbrb{\lcrc{t} } := \frac{\# \lcrc{E \in \cE(X, cX) : \frac{a_p(E)w(E)}{2\sqrt{p}} = t, p \nmid N(E)}}{ \# \cE(X, cX)}, \qquad 
    \mu_{\mathrm{WVST}}(I) := \sum_{\substack{t \in I \\ 2t\sqrt{p} \in \bZ }} \mu_{\mathrm{WVST}}(\lcrc{t}).
\end{align*}
We define the unweighted version $\mu_{\VST}$ similarly. 
We note that these measures are discrete for each $X$ and $p$, so they do not literally satisfy $d \mu(z) = (1 + h(z))d \mu_{\ST}(z)$.
Nevertheless, the difference $\mu_{\WVST} - \mu_{\ST}$ is a signed measure, and we only consider its action against test functions such as $g_t$.
Thus, the approximation with $1+h(z)$ should be understood after a suitable smoothing.

Our heuristic is that, when tested against $g_{t}$, the difference between $\mu_{\WVST}$ and $\mu_{\ST}$ contains a systematic term of size $\sqrt{p}^{-1}$.
More precisely, at the level of the observables detected by $g_t$, we heuristically have
\begin{align} \label{eqn: pre Heuristic}
    \mu_{\WVST} = \mu_{\ST} + \frac{1}{\sqrt{p}}\eta_{c, X, p} + R_{c, X, p} + E_{c, X, p}
\end{align}
where $\eta = \eta_{c, X, p}$ is a signed measure of total mass $0$, $R_{c, X, p}$ is the oscillatory term, and $E_{c, X, p}$ is a lower-order error term satisfying
\begin{align*}
    \int_{-1}^1 g_t(z) \, d E_{c, X, p}(z) = o(\sqrt{p}^{-1}).
\end{align*}
To remove the contribution of the oscillatory term, we introduced $\cA_{c, X, J}(t)$ in Definition \ref{def: cA}.
For a set $S$ and an element $x \in S$, we define the Dirac measure on $S$ as
\begin{align*}
    \delta_x(A) := \begin{cases}
        1 & \textrm{if } x \in A, \\
        0 & \textrm{if } x \not\in A.
    \end{cases}
\end{align*}
Let
\begin{align*}
    x_{E, p} &:= \frac{a_p(E)w(E)}{2\sqrt{p}},  \quad 
    \nu_{c, X, J} := \frac{1}{\#\cE(X, cX)} \sum_{E \in \cE(X, cX)} \frac{\log (N(E)v_J)}{N(E)|J|} \sum_{\substack{p/N(E) \in J \\ p \nmid N(E)}} \sqrt{p} \delta_{x_{E, p}}.
\end{align*}
We note that $\nu_{c, X, J}$ itself is not a probability measure since the total mass is not $1$.
Let 
\begin{align*}
    M_{c, X, J} := \nu_{c, X, J}([-1, 1]), \qquad 
    \mu_{c, X, J} := \frac{\nu_{c, X, J}  }{M_{c, X, J}}
\end{align*}
so that $\mu_{c, X, J}$ is the probability measure.
Let
\begin{align*}
    \cA_{c, X, J}(t) &:= \int_{-1}^1 g_t(z) d\nu_{c, X, J}(z)
    = M_{c, X, J} \int_{-1}^1 g_t(z) d\mu_{c, X, J}(z) \\
    &= \frac{1}{\# \cE(X, cX)}
    \sum_{E \in \cE(X, cX)} \frac{\log (N(E)v_J)}{N(E)|J|} \sum_{\substack{\frac{p}{N(E)} \in J \\ p \nmid N(E)}} \sqrt{p} \, g_t\lbrb{\frac{a_p(E)w(E)}{2 \sqrt{p}}},
\end{align*}
and
\begin{align*}
    B_{c, X}(J) &:=
    \frac1{\#\cE(X, cX)}
    \sum_{E\in\cE(X, cX)}
    \frac{\log (N(E)v_J)}{N(E)|J|} 
    \sum_{\substack{\frac{p}{N(E)}\in J \\p\nmid N(E)}} a_p(E)w(E).
\end{align*}
We note that $\cA_{c, X, J} = M_{c, X, J}\cA_{\mu_{c, X, J}}(t)$ and $B_{c, X}(J) = M_{c, X, J} B_{\mu_{c, X, J}}$, so the proportions are same.
Similarly, we define
\begin{align*}
    \cA_{c, X, J}^0(t) &:=\frac{1}{\# \cE(X, cX)}
    \sum_{E \in \cE(X, cX)} \frac{\log (N(E)v_J)}{N(E)|J|} \sum_{\substack{\frac{p}{N(E)} \in J \\ p \nmid N(E)}} \sqrt{p} \, g_t\lbrb{\frac{a_p(E)}{2 \sqrt{p}}} \\
    B_{c, X}^0(J) &:=
    \frac1{\#\cE(X, cX)}
    \sum_{E\in\cE(X, cX)}
    \frac{\log (N(E)v_J)}{N(E)|J|} 
    \sum_{\substack{\frac{p}{N(E)}\in J \\p\nmid N(E)}} a_p(E).
\end{align*}
Then, Lemma \ref{lem: heu to conj} leads to the conjecture
\begin{align*}
    \frac{\cA_{c, X, J}(t)}{B_{c, X}(J)}, \quad  \frac{\cA_{c, X, J}^0(t)}{B_{c, X}^0(J)} \to \Psi_{\mathrm{tilt}}(t).
\end{align*}
Let
\begin{align*}
    R(t) := \cA_{c, X, J}(t) - B_{c, X}(J)\Psi_{\mathrm{tilt}}(t), \qquad 
    R^0(t) := \cA_{c, X, J}^0(t) - B_{c, X}^0(J)\Psi_{\mathrm{tilt}}(t).
\end{align*}
Then
\begin{align*}
    \left\| \frac{\cA_{c, X, J}(t)}{B_{c, X}(J)} - \Psi_{\mathrm{tilt}} \right \|_{L^2} = \frac{\|R \|_{L^2}}{|B_{c, X}(J)|}, \qquad 
    \left\| \frac{\cA_{c, X, J}^0(t)}{B_{c, X}^0(J)} - \Psi_{\mathrm{tilt}} \right \|_{L^2} = \frac{\|R^0 \|_{L^2}}{|B_{c, X}^0(J)|}.
\end{align*}
Our numerical experiment (cf. Table \ref{tbl}) supports that 
\begin{align} \label{eqn: R R0}
    \| R \|_{L^2} \approx \| R^0 \|_{L^2}.
\end{align}
By the murmuration phenomena, we expect that $|B_{c, X}(J)| \gg |B_{c, X}^0(J)|$ as $X \to \infty$.
Thus, the weighted version is expected to be cleaner.

\section{Weighted Vertical Sato--Tate distribution} \label{sec: WVST}

In this section, we provide supporting evidence for Conjecture \ref{conj: VSTW} in the height ordering.
We first prove the vertical Sato--Tate theorem for $\cE_h$ in Proposition \ref{prop: vst nonwt}.
In Theorem \ref{thm: wt dist conj1}, we show that Conjecture \ref{conj: VSTW} follows from an equidistribution assumption on the root numbers of elliptic curves.
Finally, for a restricted family and primes for which the root numbers satisfy a suitable symmetry, we prove Conjecture \ref{conj: VSTW} in Theorem \ref{thm: cF conj1}.

One of the main inputs is \cite[Theorem 1.4]{CJ} which uses the height $H'(E):=\max\lcrc{|A|^3, |B^2|}.$
Although our normalization of the height is different, the same argument works.

\begin{lemma}
Let $p = p(X)$ be a prime satisfying $p \geq 5$ and $p = o(X^{\frac{1}{3}})$ as $X \to \infty$, and let $a$ be an integer satisfying $|a| \leq 2\sqrt{p}$.
Let $H(N)$ be the Hurwitz class number.
There is an absolute constant $\kappa$ such that
\begin{align*}
    \# \lcrc{E \in \cE_h(X) : a_p(E) = a, p \nmid N(E)}
    = \kappa \frac{(p-1) H(a^2 - 4p)}{2p^2} \frac{p^{10}}{p^{10} -1 }X^{\frac{5}{6}}
    + O\lbrb{H(a^2 - 4p)X^{\frac{1}{2}}}.
\end{align*}
\end{lemma}
\begin{proof}
For an elliptic curve $E : y^2 = x^3 + Ax + B$, the condition 
\begin{align*}
    \max \lcrc{ 4|A|^3, 27|B|^2  } \leq X
\end{align*}
is equivalent to $|A| \leq 4^{-\frac{1}{3}}X^{\frac{1}{3}}$ and $|B| \leq 27^{-\frac{1}{2}}X^{\frac{1}{2}}$.
Hence, we can obtain the same result by modifying the leading constant $c$ of \cite[Theorem 1.4]{CJ} by $4^{-\frac{1}{3}}27^{-\frac{1}{2}}c$.
\end{proof}

We note that $\#\cE_h(X) = \kappa X^{\frac{5}{6}} + O(X^{\frac{1}{2}})$ by the same argument.

\begin{proposition} \label{prop: vst nonwt}
Let $p = p(X) \geq 5$ be a prime such that $p \to \infty$ and $p = o(X^{\frac{1}{3}})$ as $X \to \infty$.
Then, 
\begin{align*}
    \lim_{X \to \infty} \frac{\# \lcrc{E \in \cE_{h}(X ) : \frac{a_p(E)}{2\sqrt{p}} \in I, p \nmid N(E) }  }{\# \cE_h(X )}
    = \frac{2}{\pi} \int_I \sqrt{1-t^2}dt.
\end{align*}
\end{proposition}

\begin{proof}
By the previous lemma, 
\begin{align*}
    \frac{\# \lcrc{E \in \cE_h(X) : a_p(E) = a, p \nmid N(E)}}{\#\cE_h(X)} = 
    \frac{p^{10}}{p^{10} - 1}\frac{(p-1)H(a^2 - 4p)}{2p^2} + O\lbrb{H(a^2 - 4p)X^{-\frac{1}{3}}}.
\end{align*}
Let $\mu_p$ be a measure on $[-1, 1]$ defined by
\begin{align*}
    \mu_p\lbrb{\lcrc{\frac{a}{2\sqrt{p}}}} = \frac{H(a^2 - 4p)}{2p}, \qquad 
    \mu_p(I) = \sum_{ \substack{ |a| \leq 2\sqrt{p} \\ a/2\sqrt{p} \in I  }} \mu_p \lbrb{\lcrc{\frac{a}{2\sqrt{p}}}}.
\end{align*}
Since 
\begin{align} \label{eqn: Hurwitz moment}
    \sum_{|a| \leq 2\sqrt{p}} H(a^2 - 4p) = 2p,
\end{align}
we know that $\mu_p$ is a probability measure on $[-1, 1]$.
For any $I \subset [-1, 1]$,
\begin{align*}
\frac{\# \lcrc{E \in \cE_h(X) : \frac{a_p(E)}{2\sqrt{p}} \in I, p \nmid N(E) }}{\#\cE_h(X)}
    = \mu_p(I) + O\lbrb{ p^{-1} +    pX^{-\frac{1}{3}}}.
\end{align*}
On the other hand, Murty--Prabhu \cite{MP19} gave an effective version of \cite[Theorem 1]{Bir}.
More precisely, let $E_{A, B}$ be an elliptic curve defined by an equation $y^2 = x^3 + Ax + B$ for $A, B \in \bF_p$, and let
\begin{align*}
    N_I(p) := \#\lcrc{(A, B) \in \bF_p^2 : \Delta(A, B) \neq 0, a_p(E_{A, B})/2\sqrt{p} \in I }.
\end{align*}
Then \cite[Theorem 1.1]{MP19} shows that as $p$ goes to infinity, 
\begin{align*}
    N_I(p) - \mu_{\mathrm{ST}}(I)p^2 = O(p^{\frac{7}{4}}).
\end{align*}
Let
\begin{align*}
    N_a(p):=\sum_{\substack{[E]/\bF_p \\ a_p(E)=a}}\frac{1}{\# \Aut_{\bF_p}(E)},
\end{align*}
where the sum runs over the $\bF_p$-isomorphism classes of elliptic curves with trace of Frobenius $a$. By Deuring's theorem,
\begin{align*}
   N_a(p)=\frac{H(a^2-4p)}{2}.
\end{align*}
Each class $[E]$ is represented by exactly $(p-1)/\#\Aut_{\bF_p}(E)$ short Weierstrass models over $\bF_p$. It follows that
\begin{align*}
    N_I(p) = (p-1)\sum_{\substack{|a| \leq 2\sqrt{p} \\ a/2\sqrt{p} \in I }} N_a(p)    = (p^2-p) \mu_p(I).
\end{align*}
Hence, we have
\begin{align*}
    \mu_p(I) = \frac{N_I(p)}{p^2 - p} = \mu_{\mathrm{ST}}(I) + O \lbrb{p^{-\frac{1}{4}}}.
\end{align*}
Therefore, we obtain the result.
\end{proof}

Since the probability measure on a compact interval is determined by its moments, Proposition \ref{prop: vst nonwt} is equivalent to 
\begin{align*}
    \frac{1}{\# \cE_h(X )} \sum_{E \in \cE_h(X )} \lbrb{\frac{a_p(E)}{2\sqrt{p}}}^m
    \longrightarrow \int_{-1}^{1} t^m d\mu_{\ST}
\end{align*}
for $m \geq 0$.
Similarly, Conjecture \ref{conj: VSTW} is equivalent to 
\begin{align} \label{eqn: VST wt moment}
    \frac{1}{\# \cE_h(X )} \sum_{E \in \cE_h(X )} \lbrb{\frac{w(E)a_p(E)}{2\sqrt{p}}}^m
    \longrightarrow \int_{-1}^{1} t^m d\mu_{\ST}.
\end{align}
Since $w(E) \in \lcrc{\pm 1}$, \eqref{eqn: VST wt moment} for even $m$ is given by Proposition \ref{prop: vst nonwt}.
The odd moments are a non-trivial problem, and the first moment is precisely the normalized root number weighted trace of Frobenius appearing in the murmuration.

For an elliptic curve $\widetilde{E}$ over $\bF_p$, we define
\begin{align*}
    \cE_h(X ; \widetilde{E} ) := \lcrc{E \in \cE_h(X ) : E \bmod{p} \cong \widetilde{E} }.
\end{align*}
We recall that $\#\cE_h(X ) \asymp X^{\frac{5}{6}}$.
It is believed that the root numbers are evenly distributed if the elliptic curves are ordered by height.
More precisely,
\begin{align*}
    \sum_{E \in \cE_h(X )} w(E) = o(X^{\frac{5}{6}}).
\end{align*}
However, this is widely open; see, for example, \cite[Section 5]{BS}.
A sufficiently uniform form of root-number cancellation with respect to the mod $p$ reductions is given by
\begin{align} \label{eqn: RN evenly with local cond}
    \sum_{\widetilde{E}/\bF_p} \left| \sum_{E \in \cE_h(X ; \widetilde{E})} w(E) \right| = o(X^{\frac{5}{6}}).
\end{align}

\begin{theorem} \label{thm: wt dist conj1}
Let $p = p(X) \geq 5$ be a prime such that $p \to \infty$ and $p = o(X^{\frac{1}{3}})$ as $X \to \infty$.
Assume that \eqref{eqn: RN evenly with local cond} holds along this sequence of primes.
Then, the height-ordering version of Conjecture \ref{conj: VSTW} holds.
\end{theorem}
\begin{proof}
Let $f$ be a continuous function on $[-1,1]$.
Since $w(E)\in\lcrc{\pm1}$, we have
\begin{align*}
    f\lbrb{\frac{a_p(E)w(E)}{2\sqrt p}}
    =
    f_{\mathrm{even}}\lbrb{\frac{a_p(E)}{2\sqrt p}}
    +
    w(E)
    f_{\mathrm{odd}}\lbrb{\frac{a_p(E)}{2\sqrt p}}.
\end{align*}

We first consider the odd function.
For elliptic curves with good reduction at $p$, the value of $a_p(E)$ depends only on the isomorphism class of $E\bmod p$. 
Hence,
\begin{align*}
    &\left|
    \sum_{\substack{E\in\cE_h(X)\\ p\nmid N(E)}}
    w(E)
    f_{\mathrm{odd}}\lbrb{\frac{a_p(E)}{2\sqrt p}}
    \right| \leq
    \left\|f_{\mathrm{odd}}\right\|_{\infty}
    \sum_{ \widetilde E /\bF_p}
    \left|
    \sum_{E\in\cE_h(X ;\widetilde E)}
    w(E)
    \right|.
\end{align*}
By \eqref{eqn: RN evenly with local cond}, the right-hand side is $o(X^{\frac56})$.
Since $\#\cE_h(X )\asymp X^{\frac56},$ we obtain
\begin{align*}
    \frac{1}{\#\cE_h(X )}
    \sum_{\substack{E\in\cE_h(X )\\ p\nmid N(E)}}
    w(E)
    f_{\mathrm{odd}}\lbrb{\frac{a_p(E)}{2\sqrt p}}
    =o(1).
\end{align*}

On the other hand, by Proposition \ref{prop: vst nonwt},
\begin{align*}
    \lim_{X\to\infty}
    \frac{1}{\#\cE_h(X )}
    \sum_{\substack{E\in\cE_h(X ) \\ p \nmid N(E)}}
    f_{\mathrm{even}}\lbrb{\frac{a_p(E)}{2\sqrt p}}
    =
    \frac{2}{\pi}
    \int_{-1}^{1}
    f_{\mathrm{even}}(t)\sqrt{1-t^2}\,dt
    = 
    \frac{2}{\pi}
    \int_{-1}^{1}
    f(t)\sqrt{1-t^2}\,dt.
\end{align*}
Combining the even and odd cases, we conclude that
\begin{align*}
    \lim_{X\to\infty}
    \frac{1}{\#\cE_h(X )}
    \sum_{\substack{E\in\cE_h(X ) \\ p \nmid N(E)}}
    f\lbrb{\frac{a_p(E)w(E)}{2\sqrt p}}
    =
    \frac{2}{\pi}
    \int_{-1}^{1}
    f(t)\sqrt{1-t^2}\,dt,
\end{align*}
which is equivalent to the conjecture.
\end{proof}

Next, we review the family of elliptic curves constructed by Bhargava--Shankar \cite{BS}
where the root numbers are evenly distributed.
For each isomorphism class of elliptic curves, we take the unique Weierstrass model $y^2 = x^3 + Ax + B$ so that $A,B \in \bZ$ and there is no prime $\ell$ such that $\ell^4 \mid A$ and $\ell^6 \mid B$.
Following \cite{BS},  let $\Delta(E) := -4A^3 - 27B^2$, and let
\begin{align*}
    \Delta_p(E) : = p^{\ord_p(\Delta(E))}, \qquad \Delta_{p'}(E) := \frac{\Delta(E)}{\Delta_p(E)}.
\end{align*}
Let $w_\ell(E)$ be the local root number at $\ell$, and let $E_{d}$ be the quadratic twist of $E$ by $d$.
We define
\begin{align*}
    d(E) := w(E)w(E_{-1}), \qquad d_{\ell}(E) := w_{\ell}(E) w_{\ell}(E_{-1}).
\end{align*}

In \cite[Table 3]{BS}, the authors define a set of elliptic curves with prescribed conditions on $\ord_2(A), \ord_2(B)$, and $\ord_2(\Delta)$. 
For $(i, j) \in \lcrc{(1, \pm 1), (3, \pm 1)}$, let $G_2(i, j)$ denote the set of elliptic curves appearing in \cite[Table 3]{BS} and satisfy
\begin{align*}
    (\Delta_{2'}(E) \pmod{4}, d_2(E) ) = (i, j).
\end{align*}
Similarly, let $G_3(i, j)$ denote the set of elliptic curves appearing in \cite[Table 4]{BS} and satisfy
\begin{align*}
    (\Delta_3(E) \pmod{4}, d_3(E)) = (i, j).
\end{align*}
Let 
\begin{align*}
    \cF_1 := \bigcup_{\substack{i,j,k,m \\ ijkm \equiv 1 \,(4)}} (G_2(i, j) \cap G_3(k, m)), \qquad 
    \cF_2 := \bigcup_{\substack{i,j,k,m \\ ijkm \equiv 3 \,(4)}} (G_2(i, j) \cap G_3(k, m)).
\end{align*}
We consider two types of local conditions of elliptic curves:
\begin{enumerate}
    \item $E$ has good reduction at $\ell$, has multiplicative reduction and $\ord_{\ell}(\Delta) \in \lcrc{1, 3}$, or has additive reduction and $\ord_{\ell}(\Delta) \in \lcrc{2, 4}$.
    \item $E$ has multiplicative reduction and $\ord_{\ell}(\Delta) = 2$, or additive reduction and $\ord_{\ell}(\Delta) = 3$.
\end{enumerate}
Let $\cF_3$ be the set of elliptic curves satisfying condition (1) at every $\ell > 3$ with $\ell \equiv 3 \pmod{4}$ together with those satisfying condition (2) at exactly two such primes $\ell < 10 \, 000$ and condition (1) at all the remaining such primes.
Also, let $\cF_4$ be the set of elliptic curves satisfying condition (2) at exactly one prime $\ell < 10 \,000$ with $\ell \equiv 3 \pmod{4}$, and condition (1) at all the remaining primes $\ell > 3$ with $\ell \equiv 3 \pmod{4}$.
We replace each $\cF_i$ by
\begin{align*}
    \cF_i \cup \lcrc{E : E_{-1} \in \cF_i}
\end{align*}
for $i = 1, \ldots, 4$.
We define
\begin{align*}
    \cF^+ := \lbrb{  (\cF_1 \cap \cF_4) \cup (\cF_2 \cap \cF_3) } \cap \lcrc{\Delta(E) > 0}, \qquad 
    \cF^- := \lbrb{  (\cF_1 \cap \cF_3) \cup (\cF_2 \cap \cF_4) } \cap \lcrc{\Delta(E) < 0}
\end{align*}
and $\cF = \cF^+ \cup \cF^-$.
Then, \cite[Theorem 6]{BS} showed that
\begin{align*}
    \liminf_{X \to \infty} \frac{\# \cE_h(X) \cap \cF }{ \# \cE_h(X)} \geq 0.5501
\end{align*}
and the root numbers are equidistributed in $\cF$.

Let $\cF(X) := \cF \cap \cE_h(X)$.
We prove the height-ordering version of Conjecture \ref{conj: VSTW} for $\cF$, for primes $p \equiv 1 \pmod{4}$ in the smaller range specified below.

\begin{theorem} \label{thm: cF conj1}
Let $0 < \delta < \frac{1}{3}$ be fixed.
Let $p = p(X) \geq 5$ be a prime such that $p \equiv 1 \pmod{4}$, $p \to \infty$ and $p \leq X^{\frac{1}{3} - \delta}$ as $X \to \infty$.
Then,
\begin{align*}
    \lim_{X \to \infty} \frac{\# \lcrc{E \in \cF(X ) : \frac{a_p(E)w(E)}{2\sqrt{p}} \in I , p \nmid N(E) } }{ \# \cF(X )  } = \frac{2}{\pi} \int_I \sqrt{1- t^2} dt.
\end{align*}
\end{theorem}
\begin{proof}
We first establish the unweighted Sato--Tate distribution in $\cF(X)$.
Since $\cF$ is a finite union of large families, there are large families $\cF_j$ whose union is $\cF$.
Here, each $\cF_j$ has a fixed discriminant sign condition, either $\Delta(E) > 0$ or $\Delta(E) < 0$.
Fix a positive integer $A \geq 3$, and let $\cG_{A, j}$ be the family obtained from $\cF_j$ by retaining its local conditions at primes $\ell \leq A$, and imposing no local condition on $\ell > A$.
Let $\cG_A$ be the union of $\cG_{A, j}$.
Then, $\cF_j \subset \cG_{A, j}$ and $\cF \subset \cG_A$.

Let $N_j(X)$ denote the number of elliptic curves of height at most $X$ satisfying the discriminant sign condition of $\cF_j$, without any additional local conditions.
Let $\beta_{j,\ell}$ be the $\ell$-adic density of the local condition defining $\cF_j$, conditional on $\ell^4 \nmid A$ or $\ell^6 \nmid B$.
Since this condition has $\ell$-adic density $1-\ell^{-10}$, the conditional density is obtained by dividing the corresponding local volume by $1-\ell^{-10}$, where the volumes are computed in the $(A,B)$ coordinates.
In particular, $\beta_{j,\ell}=1$ if no additional local condition is imposed at $\ell$.
By \cite[Proposition 34]{BS}, after factoring out $\frac{\ell^{10}}{\ell^{10} - 1}$, there are constants $C_j$ satisfying $N_j(X) \sim C_j X^{\frac{5}{6}}$ and 
\begin{align*}
    \# \cF_j(X) = N_j(X) \prod_{\ell} \beta_{j, \ell} + o(X^{\frac{5}{6}}), \qquad 
    \# \cG_{A, j}(X) = N_{j}(X) \prod_{\ell  \leq A} \beta_{j, \ell} + o(X^{\frac{5}{6}}).
\end{align*}
Since $\cF_j$ is large, we have $1 - \beta_{j, \ell} \ll \ell^{-2}$ for all but finitely many primes $\ell$.
Therefore, 
\begin{align*}
    \lim_{X \to \infty} \frac{\# (\cG_{A, j}(X) \backslash \cF_j(X) ) }{X^{\frac{5}{6}}}
    = C_j\lbrb{\prod_{\ell \leq A}\beta_{j, \ell} - \prod_{\ell}\beta_{j, \ell} }
\end{align*}
which goes to $0$ as $A \to \infty$.
Since $\cG_A \setminus  \cF$ is a subset of the union of $\cG_{A, j} \setminus \cF_j(X)$, for every $\varepsilon > 0$, there exists a family $\cG_{\varepsilon} \supset \cF$ satisfying 
\begin{align*}
    \limsup_{X\to\infty}
    \frac{\#\lbrb{\cG_{\varepsilon}(X)\setminus\cF(X)}}{X^{\frac56}}
    \leq \varepsilon.
\end{align*}

Fix $\varepsilon>0$, and write $\cG=\cG_{\varepsilon}$.
We note that $\cG$ is a finite union of families defined by finitely many local conditions and a fixed discriminant sign condition.
Following the argument of \cite[Section 2.2]{CJ}, we can give the analogue of Proposition \ref{prop: vst nonwt} for $\cG$.

Let $M$ be a fixed modulus containing all the congruence conditions defining $\cG$. 
By \cite[Proposition 35 and Tables 3--4]{BS}, the local conditions at $2$ and $3$ are given by finitely many congruence conditions, which can be incorporated into $M$.
Although \cite[Theorem 1.5]{CJ} is stated for local conditions at primes at least $5$, the counting argument in \cite[Section 2.2, Proposition 2.9]{CJ}
applies with these additional fixed congruence conditions.
We also retain the prescribed sign of $\Delta(E)$,
which does not affect the lattice-point error estimate,
since the corresponding height regions have piecewise
smooth boundaries of length $O(X^{1/2})$.

Since $p\to\infty$, we have $(p,M)=1$ for all sufficiently large $X$, and since $p\leq X^{\frac{1}{3} - \delta}$, we also have $Mp\leq X^{\frac{1}{3} - \frac{\delta}{2}}$ for all sufficiently large $X$.
For an integer $a$ satisfying $|a|\leq 2\sqrt p$, we impose, in addition to the fixed conditions defining $\cG$, the local condition $a_p(E)=a.$
By the Chinese remainder theorem and the counting argument of \cite[Proposition 2.9 and Theorem 1.5]{CJ}, we obtain
\begin{align}
    \#\lcrc{E\in\cG(X):a_p(E)=a,\ p\nmid N(E)}
    &=
    C_{\cG}
    \frac{(p-1)H(a^2-4p)}{2p^2}
    \frac{p^{10}}{p^{10}-1}
    X^{\frac56}
    +
    O_{\cG}\lbrb{
        H(a^2-4p)X^{\frac12}
    },
    \label{eqn: G trace count}
\end{align}
where $C_{\cG}>0$ depends only on the fixed conditions defining $\cG$.
The same argument without imposing a condition at $p$ gives
\begin{align}
    \#\cG(X)
    =
    C_{\cG}X^{\frac56}
    +
    O_{\cG}\lbrb{X^{\frac12}}.
    \label{eqn: G total count}
\end{align}
Let
\begin{align*}
    A_p(I)
    :=
    \lcrc{
        a\in\bZ:
        |a|\leq2\sqrt p,\,
        \frac{a}{2\sqrt p}\in I
    }.
\end{align*}
Summing \eqref{eqn: G trace count} over $a\in A_p(I)$ gives
\begin{align*}
    &
    \#\lcrc{
        E\in\cG(X):
        \frac{a_p(E)}{2\sqrt{p}}\in I, p\nmid N(E),
    }
    =
    C_{\cG}X^{\frac56}
    \frac{p^{10}}{p^{10}-1}
    \frac{p-1}{2p^2}
    \sum_{a\in A_p(I)}
    H(a^2-4p)
    +
    O_{\cG}\lbrb{
        pX^{\frac12}
    },
\end{align*}
by \eqref{eqn: Hurwitz moment}.
By the definition of $\mu_p$,
\begin{align*}
    \frac{p-1}{2p^2}
    \sum_{a\in A_p(I)}H(a^2-4p)
    =
    \lbrb{1-\frac1p}\mu_p(I).
\end{align*}
Hence, by \eqref{eqn: G total count},
\begin{align*}
    \frac{
        \#\lcrc{
            E\in\cG(X):
            \frac{a_p(E)}{2\sqrt{p}}\in I,
            p\nmid N(E)
        }
    }{
        \#\cG(X)
    }
    &=
    \lbrb{1-\frac1p}
    \frac{p^{10}}{p^{10}-1}
    \mu_p(I)
    +
    O_{\cG}\lbrb{
        \frac{p}{X^{\frac13}}
    }
    \\
    &=
    \mu_p(I)
    +
    O_{\cG}\lbrb{
        \frac1p+\frac{p}{X^{\frac13}}
    }.
\end{align*}
Since $p\to\infty$, $p=o(X^{\frac13})$, and $\mu_p(I)\to\mu_{\ST}(I)$, it follows that
\begin{align*}
    \frac{\#\lcrc{E\in\cG(X):\frac{a_p(E)}{2\sqrt{p}}\in I, p \nmid N(E)}}{\#\cG(X)}
    \longrightarrow \mu_{\ST}(I).
\end{align*}
On the other hand, $\#\cF(X)\gg X^{\frac56}$, and
\begin{align*}
    &\left|
    \frac{\#\lcrc{E\in\cF(X):\frac{a_p(E)}{2\sqrt{p}}\in I, p \nmid N(E)}}{\#\cF(X)}
    -
    \frac{\#\lcrc{E\in\cG(X):\frac{a_p(E)}{2\sqrt{p}}\in I, p \nmid N(E)}}{\#\cG(X)}
    \right| \\
    &\leq
    \frac{2\#\lbrb{\cG(X)\setminus\cF(X)}}{\#\cF(X)}.
\end{align*}
Taking $X\to\infty$ and then $\varepsilon\to0$, we obtain
\begin{align*}
    \frac{\#\lcrc{E\in\cF(X):\frac{a_p(E)}{2\sqrt{p}}\in I, p \nmid N(E)}}{\#\cF(X)}
    \longrightarrow \mu_{\ST}(I).
\end{align*}

By the construction of $\cF$, the map $E\mapsto E_{-1}$ is an involution of $\cF(X)$ satisfying
\begin{align*}
    H(E_{-1})=H(E),
    \qquad
    w(E_{-1})=-w(E).
\end{align*}
Moreover, since $p\equiv1\pmod4$, the curves $E$ and $E_{-1}$ are isomorphic over $\bQ_p$, so $a_p(E_{-1})=a_p(E)$ and $p \nmid N(E)$ if and only if $p \nmid N(E_{-1})$.
Consequently, a pairing $E$ with $E_{-1}$ gives
\begin{align*}
    \frac{1}{\#\cF(X)}
    \sum_{\substack{E\in\cF(X) \\ p \nmid N(E)}}
    \mathbf{1}_{  \frac{a_p(E)w(E)}{2\sqrt{p}} \in I}
    &=
    \frac{1}{2\#\cF(X)}
    \sum_{\substack{E\in\cF(X) \\ p \nmid N(E)}}
    \lbrb{
        \mathbf{1}_{  \frac{a_p(E)w(E)}{2\sqrt{p}} \in I}
        +
        \mathbf{1}_{  \frac{a_p(E_{-1})w(E_{-1})}{2\sqrt{p}} \in I}
    }
    \\
    &=
    \frac{1}{2\#\cF(X)}
    \sum_{\substack{E\in\cF(X) \\ p \nmid N(E)}}
    \lbrb{
        \mathbf{1}_{  \frac{a_p(E)w(E)}{2\sqrt{p}} \in I}
        +
        \mathbf{1}_{  \frac{-a_p(E)w(E)}{2\sqrt{p}} \in I}
    }
    \\
    &=
    \frac{1}{2\#\cF(X)}
    \sum_{\substack{E\in\cF(X) \\ p \nmid N(E)}}
    \lbrb{
        \mathbf{1}_{  \frac{a_p(E)}{2\sqrt{p}} \in I}
        +
        \mathbf{1}_{  \frac{-a_p(E)}{2\sqrt{p}} \in I}
    }
    \\
    &\longrightarrow
    \frac{\mu_{\ST}(I)+\mu_{\ST}(-I)}{2}
    =
    \frac{2}{\pi}\int_I\sqrt{1-t^2}\,dt,
\end{align*}
as $X \to \infty$.
\end{proof}

\section{Numerical data} \label{sec: data}

In this section, we give some plots supporting the conjectures.
Throughout this section, all prime sums and curve–prime pair counts are restricted to primes $p \geq 5$.
We first consider the conductor ordering.
In this case, our dataset is the isomorphism classes of elliptic curves whose conductor is in $[X, 2X)$ for $X \in \lcrc{ 5\,000, 10\,000, 20\,000, 40\,000}.$

All numerical averages in this section include CM curves and are normalized by the total number of isomorphism classes in the specified shell. Since we use LMFDB \cite{LMFDB}, which contains all elliptic curves of conductor $< 500\,000$, our dataset is complete for the ranges considered here.
We recall that
\begin{align*}
    \cA_{c, X, J}(t) &:= \frac{1}{\# \cE(X, cX)}
    \sum_{E \in \cE(X, cX)} \frac{\log (N(E)v_J)}{N(E)|J|} \sum_{\substack{\frac{p}{N(E)} \in J \\ p \nmid N(E)}} \sqrt{p} \, g_t\lbrb{\frac{a_p(E)w(E)}{2 \sqrt{p}}}, \\
    B_{c, X}(J) &:=
    \frac1{\#\cE(X, cX)}
    \sum_{E\in\cE(X, cX)}
    \frac{\log (N(E)v_J)}{N(E)|J|} 
    \sum_{\substack{\frac{p}{N(E)}\in J \\p\nmid N(E)}} a_p(E)w(E).
\end{align*}
In this section, we use
\begin{align*}
    J_j = [0.02 + 0.01j, 0.03 + 0.01j ), \qquad j = 0, \cdots, 97
\end{align*}
so that $J_j$ give a partition of $[0.02, 1)$.
Hence, 
\begin{align*}
    J_j = [v_{J_j} - 0.005, v_{J_j} + 0.005), \qquad v_{J_j} = 0.025, 0.035, \cdots, 0.995.
\end{align*}
We sometimes use $B_{c, X}(v_J)$ instead of $B_{c, X}(J)$, especially in a plot.
For each $J$, the number of curve-prime pairs to compute $\cA_{c, X, J}$ and $B_{c, X}(J)$ is 
\begin{align*}
    \sum_{ E \in \cE(X, 2X)  } \# \lcrc{p : \frac{p}{N(E)} \in J, p \nmid N(E) }.
\end{align*}
For a double check, the number of isomorphism classes in the range and the number of curve-prime pairs needed are summarized in the next table.
\begin{align*}
    \begin{array}{|c|r|r|}
    \hline 
    X     &  \# \textrm{ of isom. class}  & \# \textrm{ of curve-prime pairs}  \\ \hline 
    5\, 000   & 33\,614  & 30\,753\,710 \\ \hline
    10\, 000  & 67 \, 848 & 114\,679\,292 \\ \hline 
    20\,000 & 133\,556 & 418\,227\,984  \\ \hline 
    40\,000 & 261\,564 & 1\,525\,743\,409 \\ \hline
    \end{array}
\end{align*}

\begin{figure}[htbp]
    \centering
    \includegraphics[width=0.7\textwidth]{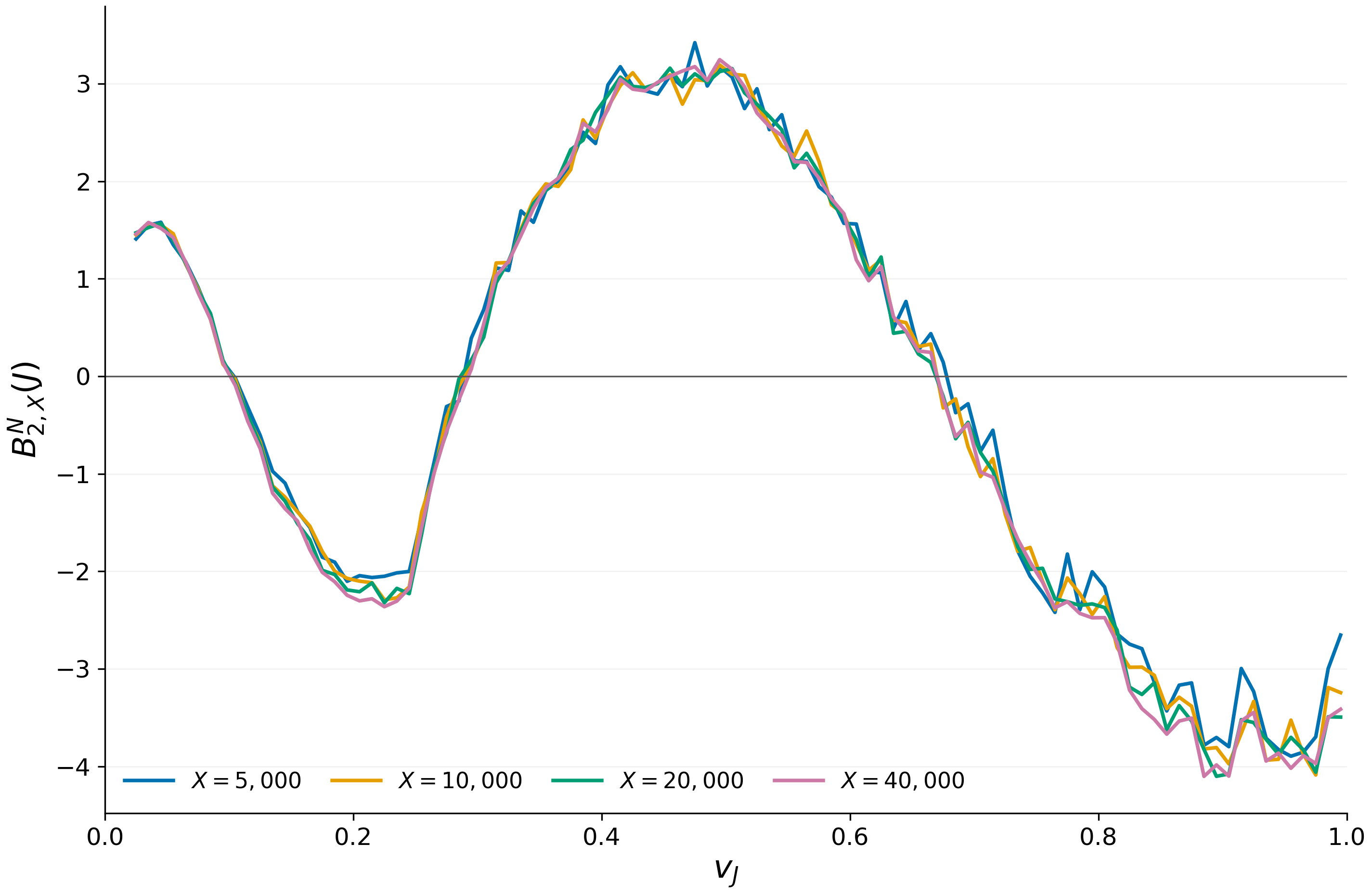}
    \caption{Plots of $B_{2,X}(J)$, conductor order}
    \label{fig:B-v}
\end{figure}

Figure \ref{fig:B-v} shows $B_{c, X}(J)$ for $c = 2$ and $X \in \lcrc{ 5\,000, 10\,000, 20\,000, 40\,000}.$
The stability of $B_{2, X}(J)$ provides numerical evidence for the conductor analogue of \cite[Conjecture 1]{SS}.

We consider Conjecture \ref{conj: asymmetry}.
To give numerical evidence, it is natural to plot
\begin{align*}
    \Psi_{\mathrm{tilt}}(t) = -\frac{8}{3\pi} (1-t^2)^{\frac{3}{2}}, \qquad 
    \Psi_{\mathrm{tr}} = -\frac{2}{\pi}\sqrt{1-t^2}, \qquad  \frac{\cA_{c, X, J}(t)}{B_{c, X}(J)}
\end{align*}
in the same plane. 
However, as one can see in Figure \ref{fig:B-v}, $B_{2, X}(J) \approx 0$ near some $v_J$.
To avoid division by a small amplitude, we select the bins as follows.
Let $\operatorname{SE}(B_{2,X}(J))$ denote the estimated standard error of $B_{2,X}(J)$.
For each ordering separately, we first retain the bins satisfying $|B_{2,X}(J)| > 2\operatorname{SE}(B_{2,X}(J))$ for at least two of the three values $X=5\,000,10\,000,20\,000$.
Among these bins, we display at $X=40\,000$ only those satisfying the same inequality at that scale.
This leaves $96$ bins for the conductor ordering and $61$ bins for the height ordering.

\begin{figure}[htbp]
    \centering
    \includegraphics[width=0.7\textwidth]{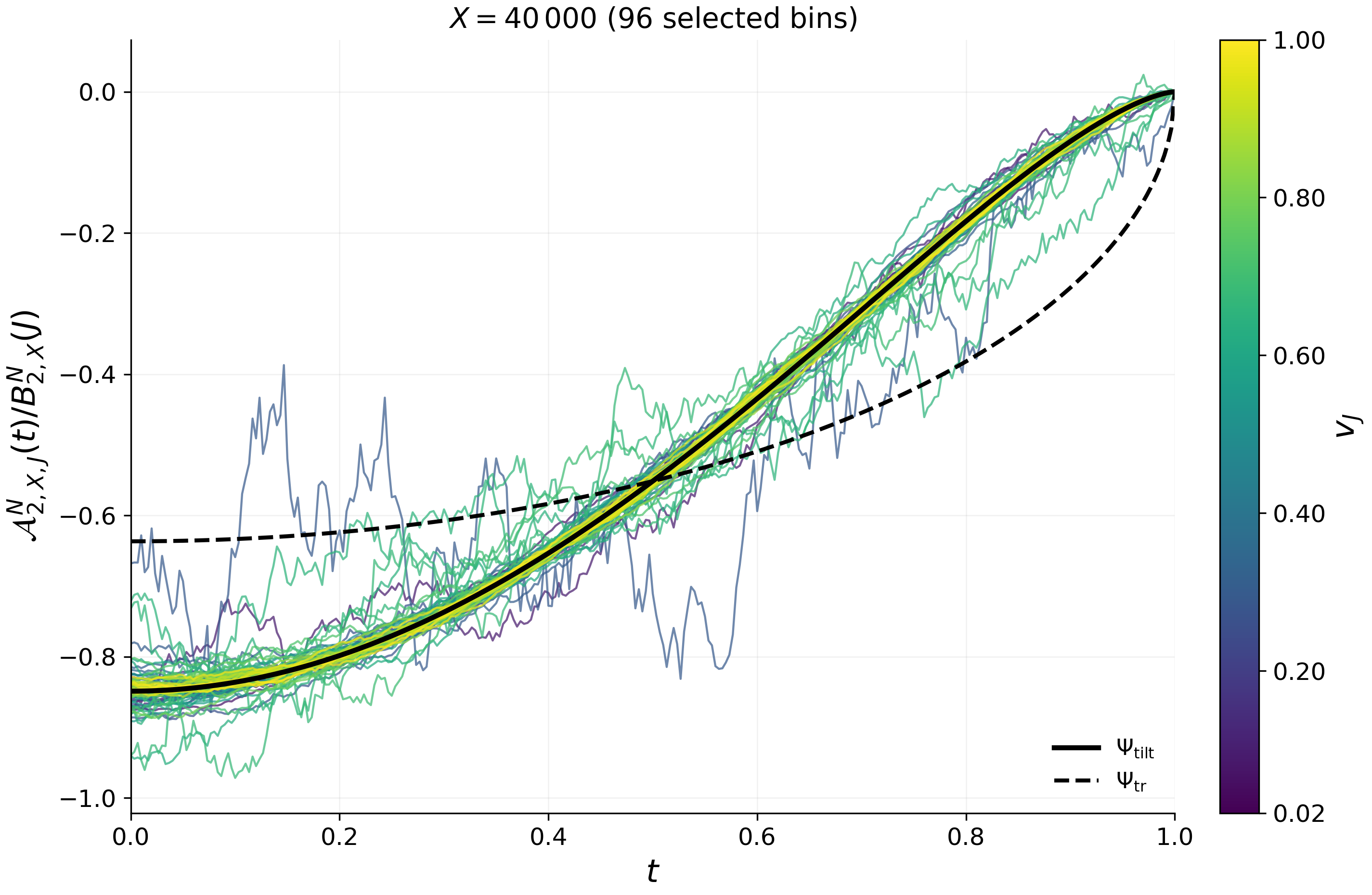}
    \caption{Plots of $\Psi_{\mathrm{tilt}}(t)$,  $\Psi_{\mathrm{tr}}(t)$ and $\frac{\cA_{2, X, J}(t)}{B_{2, X}(J)}$ for $X = 40\, 000$.}
    \label{fig:A/B}
\end{figure}

By removing $v_J$ satisfying $B_{2, X}(J) \approx 0$, there are total $96$ remaining $v_J$.
Figure \ref{fig:A/B} shows, on a larger scale, the conductor-order data already displayed in Figure \ref{fig:intro cond}.
More precisely, it plots $\Psi_{\mathrm{tilt}}(t)$, $\Psi_{\mathrm{tr}}(t)$, and $\frac{\cA_{c,X,J}(t)}{B_{c,X}(J)}$ for $X=40\,000$ and the selected intervals $J$.

\begin{figure}[htbp]
    \centering
    \begin{subfigure}[t]{0.48\textwidth}
        \centering
        \includegraphics[width=\textwidth]{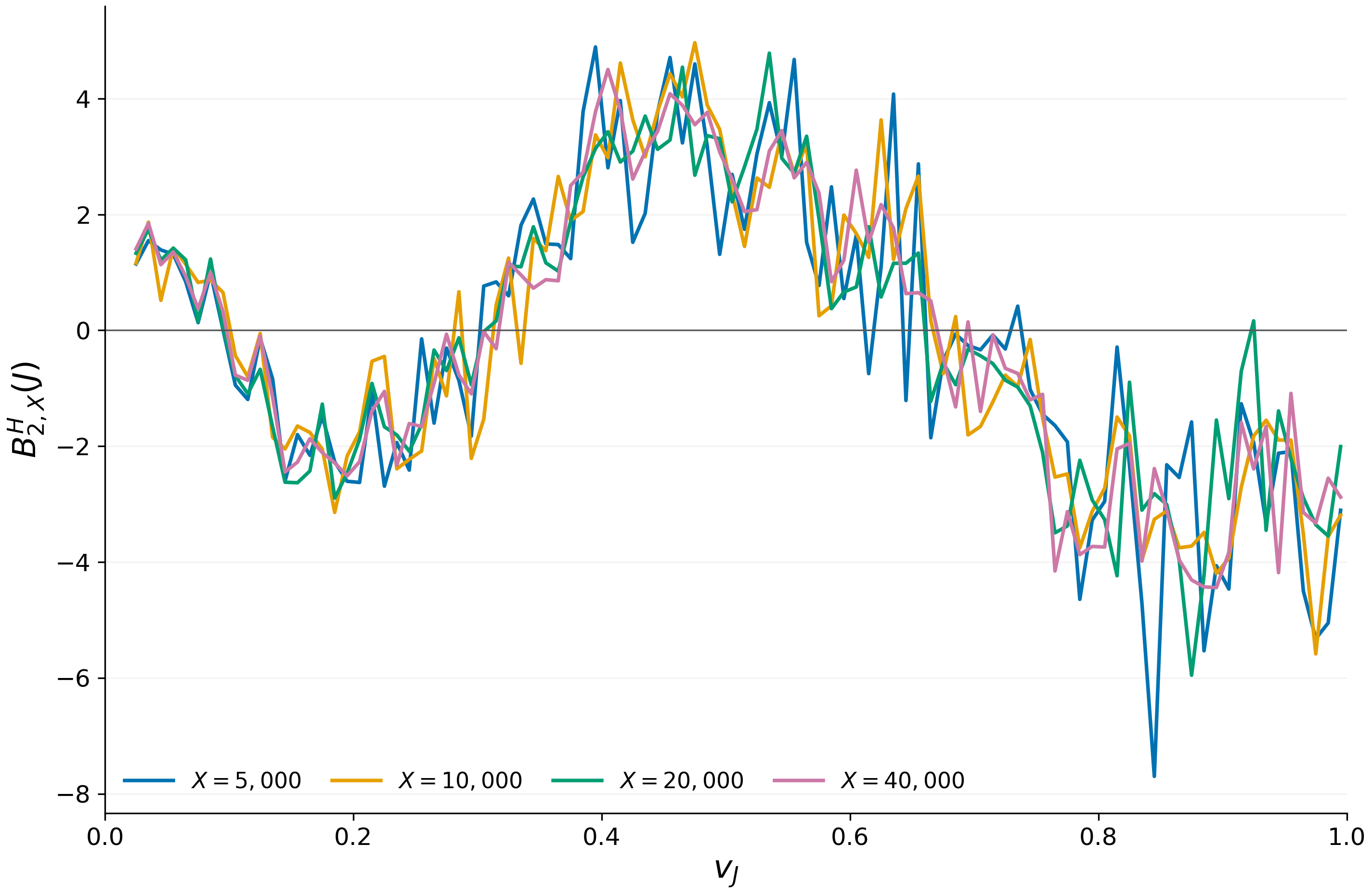}
        \caption{Plots of $B_{2,X}(J)$ with height ordering.}
        \label{fig:B-v-ht}
    \end{subfigure}
    \hfill
    \begin{subfigure}[t]{0.48\textwidth}
        \centering
        \includegraphics[width=\textwidth]{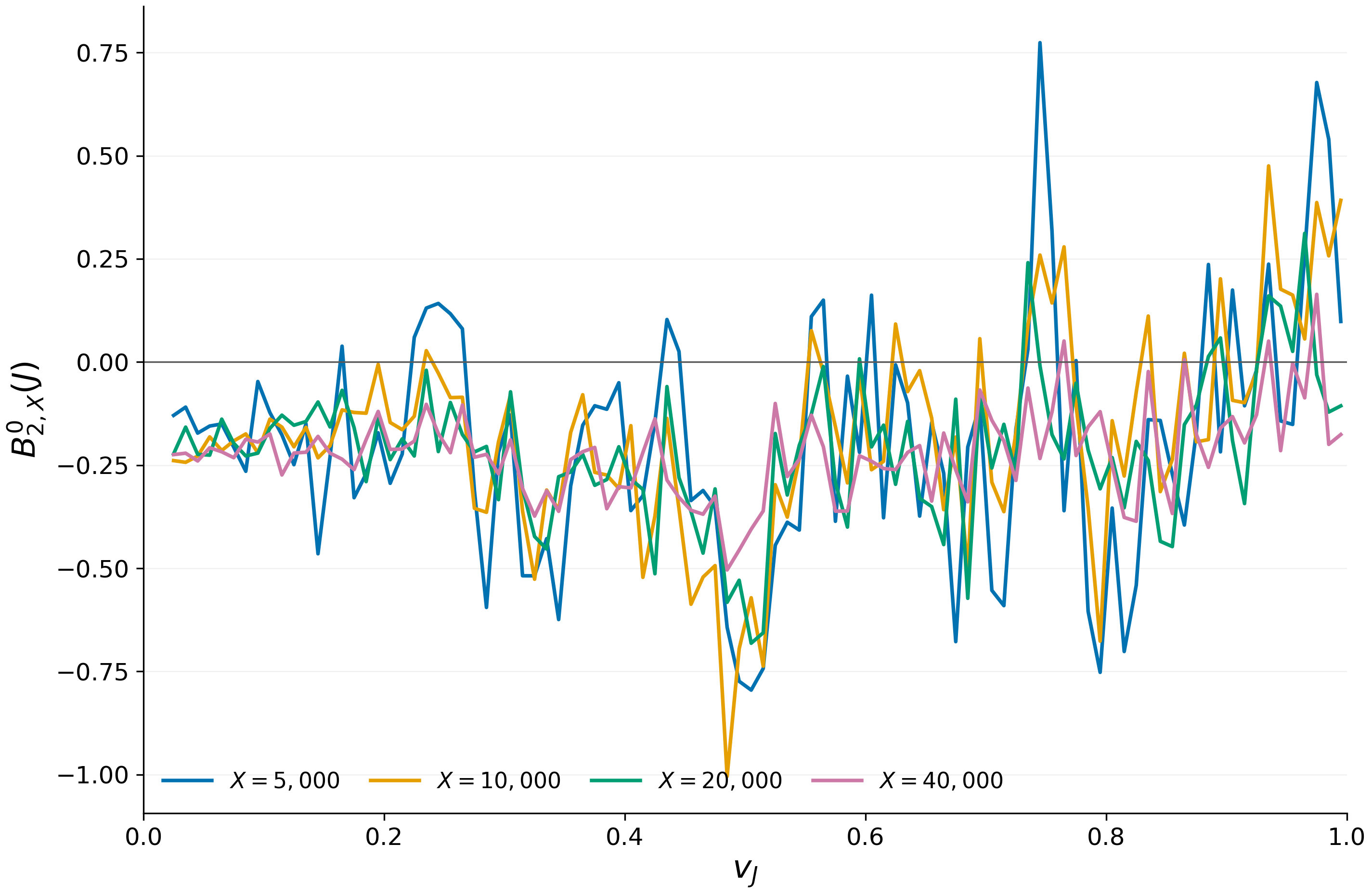}
        \caption{Plots of $B_{2,X}^0(J)$ with conductor ordering.}
        \label{fig:B0 cond}
    \end{subfigure}
    \caption{First-moment profiles for $c=2$ and $X=5000,10000,20000,40000$: (a) weighted height ordering and (b) unweighted conductor ordering. The panels use different vertical scales.}
\end{figure}

Similarly, we can reproduce Figure \ref{fig:intro height} for the height order and Figure \ref{fig:intro unwt} for the unweighted distribution with conductor order.
We choose the same parameter $X \in \lcrc{5\,000, 10\,000, 20\,000, 40\,000 }$ in the case of height order, and consider the family of isomorphism classes of elliptic curves whose height is in $[X, 2X)$.
For each ordering, the weighted and unweighted statistics use the same curve sample and curve prime pairs.
In the height order case, we use $H(E) = \max \lcrc{ 4|A|^3, 27B^2  }.$
Then, 
\begin{align*}
    \begin{array}{|c|r|r|}
    \hline 
    X     &  \# \textrm{ of isom. class}  & \# \textrm{ of curve-prime pairs}  \\ \hline 
    5\, 000  & 484    & 2\,942\,059   \\ \hline 
    10\,000 & 870   &10\,426\,131   \\ \hline 
    20\,000 &1\,386 &30\,356\,884  \\ \hline 
    40\,000 &2\,682 &111\,789\,672  \\ \hline 
    \end{array}
\end{align*}
We do not repeat Figure \ref{fig:intro height} and Figure \ref{fig:intro unwt} here.
Figure \ref{fig:B-v-ht} gives the plots of $B_{2, X}(J)$ whereas Figure \ref{fig:B0 cond} shows those for $B_{2, X}^0(J)$.
Even though $B_{2, X}(J)$ with height ordering is noisy, the pattern of the murmuration is still visible in Figure \ref{fig:B-v-ht}.
In contrast, no comparably clear pattern is visible in Figure \ref{fig:B0 cond}. 
The number of admissible intervals $J$ is $61$ and $90$, respectively.

The height-order plots in Figure \ref{fig:intro height} are noticeably noisier than the conductor-order counterparts in Figure \ref{fig:intro cond}.
Partially, this is because there are fewer elliptic curves in the same range.

For the height ordering, additional numerical comparisons suggest that the unnormalized residual norms $\|\cA_{2,X,J}-B_{2,X}(J)\Psi_{\mathrm{tilt}}\|_{L^2}$ tend to decrease as $X$ increases over the range considered.
Additional numerical comparisons (not displayed here) suggest that using the alternative height $H'(E)=\max\{|A|^3,B^2\}$ from \cite{CJ} produces larger fluctuations in the corresponding plots than using $H(E)$, for the same values of $X$.

For the comparison of weighted and unweighted residual errors in \eqref{eqn: R R0}, we recall that 
\begin{align*}
    R_{c, X, J}(t) := \cA_{c, X, J}(t) - B_{c, X}(J) \Psi_{\mathrm{tilt}}(t), \qquad 
    R_{c, X, J}^0(t) := \cA_{c, X, J}^0(t) - B_{c, X}^0(J) \Psi_{\mathrm{tilt}}(t).
\end{align*}
For $c=2$ and $X=40\,000$, we compare the weighted and unweighted residuals on the common set of $90$ bins satisfying both $|B_{2,X}(J)| > 2\operatorname{SE}(B_{2,X}(J))$ and $ |B_{2,X}^0(J)| > 2\operatorname{SE}(B_{2,X}^0(J))$.
For these intervals, our numerical computations give the following table. 

\begin{table}[ht]
\centering
\begin{tabular}{|l|rrr|} \hline 
  parameter & Q1 & Median & Q3 \\ \hline
  $\|R_{2, 40\, 000, J}(t) \|_{L^2}$ & 0.010691 & 0.015106 & 0.020817 \\
  $\|R_{2, 40\, 000, J}^0(t) \|_{L^2}$ & 0.010773 & 0.015189 & 0.021928 \\ \hline
  $\|R_{2, 40\, 000, J}(t) \|_{L^2}/|B_{2, 40\, 000}(J)|$ & 0.004797 & 0.007601 & 0.013049 \\
  $\|R_{2, 40\, 000, J}^0(t) \|_{L^2}/|B_{2, 40\, 000}^0(J)|$ & 0.041486 & 0.064960 & 0.095102 \\ \hline
\end{tabular}
\caption{Quartiles of the residual norms over the common set of $90$ selected bins.}
\label{tbl}
\end{table}

Table~\ref{tbl} shows that the weighted and unweighted raw residual norms have similar quartiles over the common set of selected bins.
The raw residuals $\| R \|_{L^2}$ and $\| R^0 \|_{L^2}$ are essentially the same size.
After normalizing by the amplitude $B$, however, the difference becomes substantial: the median normalized residual in the unweighted case is about $8$ times that in the weighted case. 
Thus, in this numerical range, the cleaner weighted figure appears to arise primarily from the larger value of $B_{c, X}(J)$, which is consistent with the murmuration.

\end{document}